\documentclass{amsart}
\usepackage{amsmath,amscd,amssymb}
\usepackage{amsfonts}
\usepackage[all]{xy}
\usepackage{mathtools}
\usepackage{enumerate}
\usepackage{xcolor,mathrsfs}
\usepackage[margin=1in]{geometry}
\usepackage[hidelinks]{hyperref}
\usepackage[expansion=false]{microtype}
\newif\ifshowchanges
\showchangestrue

\newcommand{\GG}{\mathbb G}
\newcommand{\Crit}{\operatorname{Crit}}
\numberwithin{equation}{subsection}
\theoremstyle{plain}

\newtheorem{thm}[subsection]{Theorem}

\newtheorem{prop}[subsection]{Proposition}
\newtheorem{lemma}[subsection]{Lemma}
\newtheorem{cor}[subsection]{Corollary}

\theoremstyle{definition}
\newtheorem{defn}[subsection]{Definition}
\newtheorem*{defn*}{Definition}
\newtheorem{example}[subsection]{Example}

\newtheorem{notn}[subsection]{Notation}
\newtheorem{cont}[subsection]{Contents}
\newtheorem{ackn}[subsection]{Acknowledgement}
\theoremstyle{remark}
\newtheorem{rem}[subsection]{Remark}

\newcommand{\Ql}{\mathbb Q_l}
\newcommand{\PP}{\mathbb P}
\newcommand{\Aff}{\mathbb A}

\newcommand{\Tr}{\operatorname{Tr}}
\newcommand{\rk}{\operatorname{rank}}
\newcommand{\Sw}{\operatorname{Sw}}

\begin{document}
\title{A signature theorem in positive characteristic}
\author{Ambrus P\'al}
\date{November 18, 2026}
\address{Mathematical Institute, E\"otv\"os Lor\'and University
1117 Budapest, P\'azm\'any P\'eter s\'et\'any 1/C, Hungary; \newline \hspace*{4mm} 
Department of Mathematical Sciences, UAEU,  UAE}
\email{ambrus.pal@uaeu.ac.ae}
\begin{abstract} We prove a positive-characteristic analogue of Hirzebruch's signature
theorem for the Grothendieck--Witt class of the $l$-adic middle intersection
pairing of a smooth projective variety of even dimension, with $l$ invertible
in the ground field. Using Laumon's Fourier-transform method, we prove a
product formula for the determinant of the cohomology pairing attached to
a symplectic local system on the projective line. A blow-up formula reduces
the determinant calculation to Lefschetz fibrations, where we apply the
product formula. For $l=2$, we also use a dyadic version of the van der Blij
congruence, the \'etale Wu formula, and a congruence of characteristic
numbers modulo eight.
\end{abstract}
\maketitle
\pagestyle{myheadings}
\markboth{Ambrus P\'al}{A signature theorem in positive characteristic}

\section{Introduction}

\begin{defn}\label{coefficient-conventions} For every field $F$ of characteristic different from two let $\widehat{\mathrm W}(F)$ denote its Grothendieck--Witt ring of quadratic forms over $F$, where by the latter we mean nondegenerate symmetric bilinear forms. For every $a\in F^\times$ let
$\langle a\rangle$ denote the one-dimensional quadratic form with Gram matrix $(a)$, and for every quadratic form $q$ let $[q]$ denote the class of $q$. We will suppress brackets when there is no ambiguity by slight abuse of notation. Finally let $\mathbb H=\langle1\rangle+\langle-1\rangle$ and let $\mathrm W(F)=\widehat{\mathrm W}(F)/(\mathbb H)$ denote the Witt ring of $F$. 
\end{defn}
\begin{defn}\label{betti-euler} Let $X$ be a smooth projective variety over $\mathbb C$ of
pure even dimension $n=2m$. Let $b_q(X)=\dim H^q(X,\mathbb Q)$ denote the $q$-th Betti number of $X$, as usual, and also set $r(X)=\sum_{q<n}(-1)^qb_{q}(X)$. Note that the Betti cohomology group $H^n(X,\mathbb Q)$ of $X$ is equipped with a quadratic form over $\mathbb Q$, namely the composition of the cup product and the trace map $H^{2n}(X,\mathbb Q)\to\mathbb Q$. We define the {\it Betti Euler characteristic} of $X$ as
$$\chi_{B}(X)=
[H^n(X,\mathbb Q)]+r(X)\cdot\mathbb H\in\widehat{\mathrm{W}}(\mathbb Q).$$
\end{defn}
Our first aim is to express this class in terms of characteristic classes of $X$.

\begin{defn}\label{L-polynomials} Let $l_d(x_1,\ldots,x_n)\in\mathbb Q[x_1,x_2,\ldots,x_n]$ be the homogeneous part of total degree $d$ of the formal power series
$$\prod_{i=1}^n\frac{x_i}{\tanh x_i},\quad\textrm{where}\quad
\frac{x}{\tanh x}=\sum_{k\geq0}\frac{2^{2k}B_{2k}}{(2k)!}x^{2k},$$
and $B_{2k}\in\mathbb Q$ is the $2k$-th Bernoulli number. Clearly the polynomial $l_d$ is symmetric, so by the fundamental theorem on symmetric polynomials there is a unique polynomial $L_d\in\mathbb Q[s_1,s_2,\ldots,s_n]$ such that $l_d=L_d(\sigma_1,\ldots,\sigma_n)$, where
$$\sigma_i=\sum_{1\leq j_1<\cdots<j_i\leq n}x_{j_1}\cdots x_{j_i}$$
is the $i$-th elementary symmetric polynomial in the variables $x_1,x_2,\ldots,x_n$. Moreover $L_d$ is homogeneous of weighted degree $d$, where we set $\deg\sigma_i=i$. 
\end{defn}

\begin{defn}\label{1.4def} Let $X$ be smooth projective of pure dimension $n$ over a field. Write $c_i=c_i(T_X)\in\mathrm{CH}^i(X)$. The top Chern number of $X$ is
$c(X)=\deg c_n$. When $n$ is even, the $L$-genus of $X$ is $L(X)=\deg L_n(c_1,\ldots,c_n)$, with the degree map extended $\mathbb Q$-linearly.
\end{defn}
\begin{thm}\label{classical} The numbers $c(X), L(X)$ are integers, have the same parity, and
$$\chi_{B}(X)=\frac{c(X)+L(X)}{2}\langle1\rangle+\frac{c(X)-L(X)}{2}\langle-1\rangle\quad\text{in }\widehat{\mathrm W}(\mathbb Q).$$
\end{thm}
\begin{rem} It is clear from the definition that $c(X)$ is an integer, but not so for
$L(X)$. However it is sufficient to show that $\frac{c(X)-L(X)}{2}$ is an integer, since
this implies that $L(X)$ is an integer, and has the same parity as $c(X)$.
\end{rem}
The theorem above follows at once from the classical Gauss--Bonnet formula and Hirzebruch's signature theorem, and the classification of unimodular rational quadratic forms over $\mathbb Q$ (see Theorem \ref{local-global} below). However its formulation has the advantage that since it describes a class in the Grothendieck--Witt ring, it also makes sense in positive characteristic. We first define the corresponding $l$-adic class.

\begin{defn}\label{l-euler} Let $k$ be algebraically closed of characteristic $p>0$, let $l\ne p$ be a prime, and let $X/k$ be smooth projective of pure dimension $n=2m$. Put $b_i(X)=\dim H^i(X,\mathbb Q_l)$ and
$r(X)=\sum_{i<n}(-1)^i b_i(X)$. Note that these Betti numbers are independent of $l$, as the notation indicates; this is a very well-known consequence of the Weil conjectures, or more precisely, Deligne's purity theorem. Equip
$H^n(X,\mathbb Q_l(m))$ with the quadratic form given by cup product
and the trace $H^{2n}(X,\mathbb Q_l(n))\to\mathbb Q_l$. For
disconnected $X$, take the sum of the component traces. Define the
\emph{$l$-adic Euler characteristic} of $X$ by
\[
\chi_l(X)=[H^n(X,\mathbb Q_l(m))]+r(X)\mathbb H
\in\widehat{\mathrm W}(\mathbb Q_l).
\]
\end{defn}
Since the theory of algebraic Chern classes exists in every characteristic, too, we may define the numbers $c(X), L(X)$ in positive characteristic as above, and hence formulate the following \begin{thm}\label{mine} Let $X$ be smooth projective of pure dimension $2m$ over an algebraically closed field of characteristic $p>0$. Then $c(X)$ and $L(X)$ are integers of the same parity, and for every prime $l\ne p$ we have
$$\chi_l(X)=\frac{c(X)+L(X)}2\langle1\rangle+
          \frac{c(X)-L(X)}2\langle-1\rangle
\quad\text{in }\widehat{\mathrm W}(\mathbb Q_l).$$
\end{thm}

\begin{defn}\label{hasse-witt} Let $F$ be again a field whose characteristic is not $2$.
Then every non-degenerate quadratic form $q$ over $F$ is isomorphic to a diagonal quadratic form:
$$\langle a_1\rangle\oplus\langle a_2\rangle\oplus
\cdots\oplus\langle a_n\rangle.$$
The Hasse--Witt classes of the quadratic form $q$ above, taking values in the mod $2$ Galois
cohomology of $F$, are defined as the cup product (see \cite{Mil}):
$$\mathrm{hw}(q)=1+\mathrm{hw}_1(q)+\cdots+\mathrm{hw}_n(q)=(1+[a_1])\cup(1+[a_2])\cup
\cdots\cup(1+[a_n]),$$
where $\mathrm{hw}_i(q)\in H^i(F,\mathbb Z/2\mathbb Z)$, and
$$[\cdot]:F^\times\longrightarrow H^1(F,\mathbb Z/2\mathbb Z)$$
is the boundary map of the mod $2$ Kummer exact sequence. The Hasse--Witt classes are independent of the diagonalisation of $q$. The most basic of these invariants is $\mathrm{hw}_1(q)$, which, under the Kummer isomorphism
$H^1(F,\mathbb Z/2\mathbb Z)\simeq F^\times/F^{\times2}$,  is the square class of the determinant of a Gram matrix of $q$. We call this square class the discriminant. It extends to a group homomorphism $\mathrm{hw}_1:\widehat{\mathrm W}(F)\to F^\times/F^{\times2}$.
\end{defn}
Theorem \ref{mine} has the following immediate

\begin{cor}\label{mine2} The number $\frac{c(X)-L(X)}2$ is an integer, and
for every prime $l\ne p$,
$$
\mathrm{hw}_1\bigl(\chi_l(X)\bigr)
=\left[(-1)^{(c(X)-L(X))/2}\right]
\in\mathbb Q_l^\times/\mathbb Q_l^{\times2}.$$

\end{cor}
Our strategy to prove Theorem \ref{mine} is to show Corollary \ref{mine2} first by using Laumon's theory of the $l$-adic Fourier transform. We use his stationary-phase theorem to deduce a determinant product formula for $l$-adic local systems equipped with a symplectic self-duality. We apply this formula to Lefschetz pencils on varieties to compute the determinant of the $l$-adic intersection pairing when there is such a pencil. We reduce to the latter case by induction on the dimension with the help of a blow-up formula. This is sufficient when $l$ is odd using the unimodularity of the $l$-adic intersection pairing and some basic results about quadratic forms over $l$-adic fields (see Corollary \ref{class_odd} and Lemma \ref{odd-determinant-criterion}). When $l=2$ we need to compute a more refined invariant than the discriminant (see Proposition \ref{spec_2}), which we compute using a dyadic analogue of van der Blij's congruence (see Theorem \ref{dyadic}) and the analogue of Wu's formula in \'etale cohomology (see \cite[Theorem 0.5]{Ur}), in terms of another characteristic number, whose definition we recall next. 

\begin{defn}\label{def1.11} Let
$$f(t)=1+\sum_{r\geq1}t^{2^r-1}=1+t+t^3+t^7+\cdots\in\mathbb Z[[t]].$$
Since $f$ has constant term $1$, its reciprocal $1/f(t)=1-t+t^2-2t^3+\cdots$ also has integer coefficients. For every $d\geq0$ let $\theta_d(x_1,\ldots,x_n)\in\mathbb Z[x_1,x_2,\ldots,x_n]$ be the homogeneous part of total degree $d$ of the formal power series
$$\prod_{i=1}^n\frac{1}{f(x_i)}.$$
Clearly the polynomial $\theta_d$ is symmetric, so by the fundamental theorem on symmetric polynomials there is a unique polynomial $\Theta_d\in\mathbb Z[s_1,s_2,\ldots,s_n]$ such that $\theta_d=\Theta_d(\sigma_1,\ldots,\sigma_n)$, where $\sigma_i$ is the $i$-th elementary symmetric polynomial as in Definition \ref{L-polynomials}. Moreover $\Theta_d$ is homogeneous of weighted degree $d$.
\end{defn}

\begin{defn}\label{wu-polynomials} Let $X$ be a smooth projective variety of dimension $2m$ over a field, and put $c_i=c_i(T_X)\in\mathrm{CH}^i(X)$. Applying the above with $n=2m$ we define
$$\lambda_m(X)=\Theta_m(c_1,c_2,\ldots,c_{2m})\in\mathrm{CH}^m(X).$$
These are the integral complex Wu polynomials applied to the virtual normal bundle; see \cite[Appendix E.1.2]{HS}.
\end{defn}

By the above the proof of the signature theorem in positive characteristic for $l=2$ is reduced to proving the following congruence:
\begin{thm}\label{cong} Let $X$ be a smooth projective variety of dimension $2m$ over an arbitrary field. Then $L(X)$ is an integer and
$$L(X)\equiv\deg\bigl(\lambda_m(X)^2\bigr)\pmod 8.$$
\end{thm}
The main advantage of the formula above is that it is a congruence between characteristic numbers, so the theory of algebraic cobordisms, in particular Merkurjev's theorem on the analogue of the integral Lazard ring (see \cite{Mer}) can be applied, which allows us to transfer the classical Wu--van der Blij congruence to positive characteristic to prove it. 
\begin{rem} Note that Theorem \ref{mine} implies that the $l$-adic Euler characteristic is a cobordism invariant in positive characteristic. If we could show the latter directly, we would have a more direct proof of our main result using Merkurjev's theorem cited above, however currently we are unable to do so without using resolutions of singularities. 
\end{rem}
\begin{cont} In the next section we study special quadratic forms, by which we mean those that have a diagonalisation with entries $\pm1$, and we prove useful conditions for a quadratic form to be special, including a local-global principle and two out of three conditions. In the third section we study unimodular quadratic forms, determine over various coefficient fields when they are special, and we use our results to quickly prove Theorem \ref{classical}. We introduce a transfer principle for congruences of characteristic numbers, and deduce various consequences about the latter in positive characteristic, including Theorem \ref{cong}, in the fourth section. In the fifth section we deduce Theorem~\ref{mine} from Corollary~\ref{mine2} using the dyadic van der Blij congruence, and reduce the corollary to Lefschetz fibrations by a blow-up formula. In the sixth section we prove our product formula for the determinant of symplectic $l$-adic local systems on the projective line (see Theorem \ref{product} below). In the final section we apply this product formula to deduce Corollary \ref{mine2} in case of a Lefschetz fibration.
\end{cont}
\begin{ackn} This paper owes a huge intellectual debt to Takeshi Saito's ideas, in particular his work on the determinant of cohomology (see \cite{S0}). We essentially copy his strategy to compute a certain $l$-adic cohomological determinant in terms of more classical invariants by applying a product formula to a local system coming from a Lefschetz fibration, which we only need to embellish in a few places. The author also acknowledges that certain parts of the initial sketches of the paper were developed via conversations with ChatGPT, but the author thoroughly reviewed and revised the manuscript, and he takes full responsibility for the final version of the paper. 
\end{ackn}

\section{Classification of special quadratic forms}

\begin{defn} Let $R$ be an integral domain and let $F$ be its fraction field. A pair $(M,\langle\cdot,\cdot\rangle)$ is an $R$-lattice if $M$ is a finitely generated, free module over $R$ equipped with an $R$-bilinear symmetric pairing $\langle\cdot,\cdot\rangle:M \times M\to R$. We say that $(M,\langle\cdot,\cdot\rangle)$ is a unimodular $R$-lattice if $\langle\cdot,\cdot\rangle$ is perfect. We say that a quadratic form $q$ over $F$ is unimodular with respect to $R$ if there is a unimodular $R$-lattice $(M,\langle\cdot,\cdot\rangle)$ such that the $F$-bilinear extension of
$\langle\cdot,\cdot\rangle$ is isomorphic to $q$. We will call such a pair
$(M,\langle\cdot,\cdot\rangle)$ a unimodular $R$-lattice for $q$. Note that a
unimodular quadratic form is automatically non-degenerate. The two cases when we will be primarily interested in this notion are when either $R=\mathbb Z$ and $F=\mathbb Q$ or $R=\mathbb Z_l$ and $F=\mathbb Q_l$. When no confusion arises, such as these, we will suppress $R$ from the terminology.
\end{defn}
\begin{notn} For every $R$ as above and for every $a\in R$ let $\langle a\rangle$ denote
the $R$-lattice $(R,\langle\cdot,\cdot\rangle)$ such that
$\langle1,1\rangle=a$. Clearly $\langle a\rangle$ is unimodular if and only if $a\in R^\times$.
\end{notn}
\begin{defn}\label{special-definition} We say that a quadratic form $q$ over a field $F$ is special if it is isomorphic to a diagonal quadratic form:
$$\langle1\rangle\oplus\cdots\oplus\langle1\rangle\oplus
\langle-1\rangle\oplus\cdots\oplus\langle-1\rangle,$$
that is, with only $1$ and $-1$ as diagonal entries. Note that if $q$ is special and $R$ is an integral domain whose fraction field is $F$ then $q$ is unimodular with respect to $R$. Indeed we can choose $M$ to be the $R$-module generated by a basis in which $q$ has such a diagonalization. Then the restriction of $q$ to $M$ takes values in $R$ and its $F$-bilinear extension is $q$. Also note that the discriminant of $q$ is
$[\pm1]$. The aim of this section and the next is to prove converses of this easy claim over various fields.
\end{defn}
\begin{lemma}\label{uni-disc} Let $q$ be a quadratic form over $F$ which is unimodular with respect to $R$. Then there is a unit $u\in R^\times$ such that
$\mathrm{hw}_1(q)=[u]$.
\end{lemma}
\begin{proof} Let $(M,\langle\cdot,\cdot\rangle)$ be a unimodular $R$-lattice for $q$. Choose a basis $e_1,\ldots,e_n$ of $M$ and let $A$ be the matrix of $\langle\cdot,\cdot\rangle$ in this basis. Because the pairing
$\langle\cdot,\cdot\rangle$ is perfect, we have $\det(A)\in R^\times$. Note that the matrix of the $F$-bilinear extension of $\langle\cdot,\cdot\rangle$ in the basis $e_1\otimes_R1,\ldots,e_n\otimes_R1$ is also $A$. Therefore $\mathrm{hw}_1(q)=[\det(A)]$, and the claim is now clear.
\end{proof}
\begin{lemma}\label{hasse-witt_zero} Let $l$ be an odd prime and let $q$ be a quadratic
form over $\mathbb Q_l$ which is unimodular with respect to $\mathbb Z_l$. Then
$\mathrm{hw}_2(q)=0$.
\end{lemma}
\begin{proof} Because $l$ is odd, every unimodular $\mathbb Z_l$-lattice $q$ can be
written as an orthogonal direct sum
$$q\cong q_1\oplus q_2\oplus\cdots\oplus q_n$$
of unimodular $\mathbb Z_l$-lattices, where each $q_i$ is of rank one by claim 92:1 of
\cite{OM} on page 246. In particular $q$ is isomorphic to a diagonal quadratic form:
$$\langle a_1\rangle\oplus\langle a_2\rangle\oplus
\cdots\oplus\langle a_n\rangle,$$
where each entry $a_i$ is in $\mathbb Z_l^\times$. However $l$ is odd, so $[a]\cup[b]=0$ for
every $a,b\in\mathbb Z_l^\times$. Therefore $\mathrm{hw}_2(q)$ is the sum of zeros, and hence
it vanishes, too.
\end{proof}
The following result is well-known:
\begin{thm}\label{local} The isomorphism class of a non-degenerate quadratic form $q$ over
$\mathbb Q_l$ is uniquely determined by its rank, discriminant and Hasse--Witt invariant
$\mathrm{hw}_2(q)\in H^2(\mathbb Q_l,\mathbb Z/2)=\mathbb Z/2$.
\end{thm}
\begin{proof} See for example Theorem 63:20 of \cite{OM} on page 170.
\end{proof}
Combining Theorem \ref{local} with Lemma \ref{hasse-witt_zero} immediately gives us the next
\begin{cor}\label{class_odd} Let $l$ be an odd prime. Then the isomorphism class of a
unimodular quadratic form $q$ over $\mathbb Q_l$ is uniquely determined by its rank and
discriminant.\qed
\end{cor}
\begin{cor}\label{class_odd2} Let $l$ be an odd prime. Then a unimodular quadratic form
$q$ over $\mathbb Q_l$ with discriminant $[\pm1]$ is special.
\end{cor}
\begin{proof} Let $r=\mathrm{rank}(q)$. Consider the following
special quadratic form $q'$ over $\mathbb Q_l$:
$$q'=\begin{cases}
r\langle 1\rangle &, \text{if}\ \mathrm{hw}_1(q)=[1],\\
(r-1)\langle 1\rangle\oplus\langle -1\rangle &, \text{if}\
\mathrm{hw}_1(q)=[-1]\ne[1].\end{cases} $$
Since the second case can occur only when $r>0$, the quadratic form $q'$ is well-defined. In either
case $q'$ is special, hence unimodular, and by construction
$\mathrm{rank}(q')=\mathrm{rank}(q)$ and $\mathrm{hw}_1(q')=\mathrm{hw}_1(q)$. Therefore
by Corollary \ref{class_odd} we get that $q\cong q'$, and hence $q$ is special, too.
\end{proof}

\begin{lemma}\label{odd-determinant-criterion} Let $l$ be odd, let $q$ be a unimodular quadratic form over $\mathbb Q_l$ of rank $b$, and let $s\in\mathbb Z$ satisfy $s\equiv b\pmod2$. If $\mathrm{hw}_1(q)=[(-1)^{(b-s)/2}]$, then
$$[q]=\frac{b+s}{2}\langle1\rangle+\frac{b-s}{2}\langle-1\rangle
\quad\text{in }\widehat{\mathrm W}(\mathbb Q_l).$$
\end{lemma}
\begin{proof} Choose $a\geq0$ so that $R=b+2a\geq |s|$. The quadratic form $q\perp a\mathbb H$ and the diagonal quadratic form $\frac{R+s}{2}\langle1\rangle\perp\frac{R-s}{2}\langle-1\rangle$ are unimodular of the same rank and determinant. They are isometric by Corollary \ref{class_odd}. We get the formula in the claim by subtracting $a\mathbb H$ in the Grothendieck--Witt group.
\end{proof}

\begin{lemma}\label{spec_odd} Let $l$ be an odd prime, and let $q,q'$ be quadratic forms over $\mathbb Q_l$. If two of the three quadratic forms $q$, $q'$, and $q\oplus q'$ are special, then the third is special too.
\end{lemma}
\begin{proof} The case where $q$ and $q'$ are special is immediate. So we only need to prove the claim when $q$ and $q\oplus q'$ are special, too, since the case where $q'$ and $q\oplus q'$ are special is obtained from this one by interchanging $q$ and $q'$. In this case their first Hasse--Witt invariants lie in the subgroup of $\mathbb Q_l^\times/\mathbb Q_l^{\times2}$ generated by $[-1]$. Hence by the Whitney formula
$$\mathrm{hw}_1(q')=
\mathrm{hw}_1(q\oplus q')-\mathrm{hw}_1(q)$$
also lies in this subgroup. Thus the discriminant of $q'$ has class $[\pm1]$.

Moreover, since $l$ is odd, every special quadratic form over $\mathbb Q_l$ has trivial second Hasse--Witt invariant. Applying the Whitney formula again gives
$$0=\mathrm{hw}_2(q\oplus q')
=\mathrm{hw}_2(q)+\mathrm{hw}_1(q)\cup\mathrm{hw}_1(q')
+\mathrm{hw}_2(q')
=\mathrm{hw}_2(q')$$
using that $[a]\cup[b]=0$ for every $a,b\in\mathbb Z_l^\times$ for odd $l$. Now choose a special quadratic form $s$ over $\mathbb Q_l$ with the same rank and
discriminant as $q'$. Such a quadratic form exists because the discriminant of
$q'$ is $[\pm1]$. The quadratic form $s$ has trivial second Hasse--Witt
invariant, so $s$ and $q'$ have the same rank, discriminant and
second Hasse--Witt invariant. By Theorem \ref{local} they are isomorphic.
Hence $q'$ is special.
\end{proof}
\begin{defn} Let $q$ be a special quadratic form over a field $F$ of characteristic different from two, with a chosen presentation
$$q\cong m\langle1\rangle\oplus n\langle-1\rangle$$
where $m,n\geq0$. For this presentation, put
$\mathrm{sign}(q)=m-n$.
Over a general coefficient field this integer can depend on the presentation. However when $q$ is a non-degenerate quadratic form over $\mathbb R$, then by Sylvester's law of inertia $q$ is isomorphic to a special quadratic form $q'$, and $\mathrm{sign}(q')$ is an isomorphism-invariant of $q$ which we will call the signature of $q$ and denote it by the same symbol. Because we can read off the number of positive and negative entries in $q'$ from its rank and signature, we get that the pair $(\textrm{rank}(q),\textrm{sign}(q))$ determines the isometry class of $q$.  When $q$ is a non-degenerate quadratic form over $\mathbb Q$, we let $\mathrm{sign}(q)$ denote the
signature of the $\mathbb R$-bilinear extension of $q$ by slight abuse of notation.
\end{defn}
\begin{lemma}\label{chebotarev_pm_one} Let $a\in\mathbb Q^\times$ be such that for every prime $l$ the image of $a$ in $\mathbb Q_l^\times/\mathbb Q_l^{\times2}$ lies in the subgroup generated by the class of $-1$. Then the class of $a$ in $\mathbb Q^\times/\mathbb Q^{\times2}$ is either
$[1]$ or $[-1]$.
\end{lemma}
\begin{proof} Assume that the assertion is false. Then the quadratic fields
$K=\mathbb Q(\sqrt a)$ and $K'=\mathbb Q(\sqrt{-1})$ are distinct, so their compositum $L=\mathbb Q(\sqrt a,\sqrt{-1})$ is a biquadratic extension of $\mathbb Q$. Let $\sigma\in\mathrm{Gal}(L/\mathbb Q)$ be the element which acts non-trivially on $K$ and trivially on $K'$. By the Chebotarev density theorem there is a prime number $l$ which is
unramified in $L$, and whose Frobenius conjugacy class is $\sigma$. This prime $l$ is also unramified in $K$ and $K'$. The Frobenius at $l$ acts trivially on $K'$, which is equivalent to $-1$ being a square in $\mathbb Q_l^\times$. On the other hand the Frobenius at $l$ acts non-trivially on $K$, which is equivalent to $a$ not being a square in $\mathbb Q_l^\times$. This contradicts the initial assumption.
\end{proof}
\begin{thm}\label{local-global1} Let $q$ be a quadratic form over $\mathbb Q$. Then $q$ is special if and only if its $\mathbb Q_l$-bilinear extension is special for every prime $l$.
\end{thm}
\begin{proof} If $q$ is special over $\mathbb Q$, then its $\mathbb Q_l$-bilinear extension is special for every prime $l$. Conversely, assume that the $\mathbb Q_l$-bilinear extension of $q$ is special for every prime $l$. Let $q'$ denote the special quadratic form
$$\frac{\mathrm{rank}(q)+\mathrm{sign}(q)}{2}\langle1\rangle+\frac{\mathrm{rank}(q)-\mathrm{sign}(q)}{2}\langle-1\rangle.$$
These coefficients are integers, since $\mathrm{rank}(q)$ and
$\mathrm{sign}(q)$ have the same parity, so $q'$ is well-defined. It will be sufficient to show that $q$ and $q'$ are isometric. By the Hasse--Minkowski local-global principle (see for example claim 66:4 of \cite{OM} on page 189) it will be sufficient to show that both the $\mathbb R$-bilinear extensions of $q$ and $q'$ are isomorphic and the $\mathbb Q_l$-bilinear extensions of $q$ and $q'$ are isomorphic for every prime number $l$. By the above this
holds for the $\mathbb R$-bilinear extensions.

Since the $\mathbb Q_l$-bilinear extension of $q$ is special for every prime $l$, the class of $\mathrm{disc}(q)$ in $\mathbb Q_l^\times/\mathbb Q_l^{\times2}$ lies in the subgroup generated by the class of $-1$ for every $l$. Therefore by Lemma \ref{chebotarev_pm_one} the class of $\mathrm{disc}(q)$ in $\mathbb Q^\times/\mathbb Q^{\times2}$ is either $[1]$ or $[-1]$. The same holds for $q'$ trivially. The discriminants have the same real square class because the real quadratic forms are isometric. The classes $[1]$ and $[-1]$ are distinct over $\mathbb R$, so the discriminants agree over $\mathbb Q$ and over every $\mathbb Q_l$.

Now let $l$ be an odd prime. Both the $\mathbb Q_l$-bilinear extension of $q$ and of $q'$
are special, and hence unimodular over $\mathbb Z_l$. They have the same rank and the same
discriminant, so by Corollary \ref{class_odd} they are isomorphic over $\mathbb Q_l$. In particular their Hasse--Witt invariants coincide at all such places. Similarly the $\mathbb R$-bilinear extensions of $q$ and $q'$ are isomorphic, so their Hasse--Witt invariants coincide at the infinite place, too.

Now we only need to show that the $\mathbb Q_2$-bilinear extensions of $q$ and $q'$ are isomorphic, too. By Hilbert reciprocity for the Hasse--Witt invariants (see Theorem 72:1 of \cite{OM} on page 203) the sum of the local invariants over all places is zero in $\mathbb Z/2\mathbb Z$. Therefore the invariants at $l=2$ must also coincide. The ranks of the $\mathbb Q_2$-bilinear extensions of $q$ and $q'$ are clearly equal, and we have
already seen that their discriminants agree, so we get that they are isomorphic by Theorem \ref{local}.
\end{proof}
\begin{prop}\label{spec_2} Let $q$ be a special quadratic form over $\mathbb Q_2$. Then $\mathrm{sign}(q)\mod8$ is an isometry-invariant of $q$, and along with $\mathrm{rank}(q)$ classifies $q$ up to isometry.
\end{prop}
\begin{proof} Write
$$
q\cong a\langle 1\rangle\oplus b\langle -1\rangle,
\qquad r=a+b.
$$
We will show that the isometry class of $q$ over $\mathbb Q_2$ is
determined by $r$ and by $b$ modulo $4$. This is equivalent to the
claim, since
$$\mathrm{sign}(q)=a-b=r-2b,$$
so for a fixed $r$ knowing $\mathrm{sign}(q)$ modulo $8$ is the same
as knowing $b$ modulo $4$. By definition
$$\mathrm{hw}_1(q)=b[-1],\qquad
\mathrm{hw}_2(q)=\binom{b}{2}[-1]\cup [-1],$$
using that the class $[1]$ is trivial. Since $[-1]\cup [-1]\neq0$, we get from Theorem
\ref{local} that knowledge of the isometry class of $q$ is the same as the knowledge of
the pair $(b\ \mathrm{mod}\ 2,\binom{b}{2}\ \mathrm{mod}\ 2)$. However the map $\mathbb
Z\to\mathbb Z/2\mathbb Z\times\mathbb Z/2\mathbb Z$ given by the rule
$b\mapsto(b\ \mathrm{mod}\ 2,\binom{b}{2}\ \mathrm{mod}\ 2)$ is surjective, and only
depends on $b\mod4$, so the claim is true.
\end{proof}
\begin{lemma}\label{lemma13} Every rank two quadratic form over $\mathbb Q_2$ with
discriminant $[-1]$ is isomorphic to $\langle1\rangle\oplus\langle-1\rangle$.
\end{lemma}
\begin{proof} This is actually true over any field whose characteristic is not two.
Because the quadratic form is non-degenerate, it takes a non-zero value, for example $a$.
We can take an orthogonal basis starting with a vector whose pairing with itself is $a$.
The quadratic form is therefore isometric to $\langle a\rangle\oplus\langle b\rangle$, with $[ab]=[-1]$. Rescaling the second basis vector gives
$\langle a\rangle\oplus\langle-a\rangle$. This quadratic form
contains the isotropic vector $(1,1)$, so it is a hyperbolic plane
and is isometric to $\langle1\rangle\oplus\langle-1\rangle$.
\end{proof}
\begin{prop}\label{2-adic2/3} Let $q,q'$ be two quadratic forms over $\mathbb Q_2$. Assume
that two quadratic forms out of the three $q$, $q'$ and $q\oplus q'$ are special. Then the third is
special, too.
\end{prop}
\begin{proof} If $q$ and $q'$ are special, then $q\oplus q'$ is clearly special. By symmetry it remains to prove the case where $q$ and $q\oplus q'$
are special. First we are going to show this when $q$ has rank one. We may assume that $q$ is isomorphic to $\langle1\rangle$, since the case when $q$ is isomorphic to $\langle-1\rangle$ follows by multiplying all quadratic forms by $-1$. If a special diagonalization of $q\oplus q'$ has a positive entry, the special quadratic form we get by removing that entry is isomorphic to $q'$ by Witt's cancellation theorem (see \cite{La}). Otherwise we have $q\oplus q'\simeq r\langle-1\rangle$ for some positive integer $r$. 

Since this quadratic form represents $1$, the quadratic form $(r+1)\langle1\rangle$ is isotropic. Note that the quadratic form $4\langle1\rangle$ is anisotropic over $\mathbb Q_2$. An isotropic vector could be scaled to have integral coordinates, with at least one coordinate odd. If the number of odd coordinates is $j$, the sum of the four squares is $j$ modulo $4$. Hence $j=4$, in which case the sum is $4$ modulo $8$, a contradiction. Therefore $r\geq4$. Proposition \ref{spec_2} gives $4\langle-1\rangle\simeq4\langle1\rangle$. Replacing four negative entries hence gives a positive entry in a special diagonalisation of $q\oplus q'$, so we may argue as above.

We prove the general case by induction on $\mathrm{rank}(q)$. By the above we may assume that $\mathrm{rank}(q)>1$, and the claim is true for special quadratic forms of smaller rank. Since $q$ is special, we may write
$$q\cong q_0\oplus q_1,$$
where $q_0$ has rank one and is isomorphic to either $\langle 1\rangle$
or $\langle -1\rangle$, and where $q_1$ is also special. Since $q\oplus q'$ is special, we get that
$$q_0\oplus(q_1\oplus q')\cong q\oplus q'$$
is special, too. Using the rank one case for the pair $q_0$ and $q_1\oplus q'$, we conclude that $q_1\oplus q'$ is special. Now $q_1$ is special and has rank strictly smaller than $\mathrm{rank}(q)$. Hence the induction hypothesis, applied to the pair $q_1$, $q'$, implies that $q'$ is special.
\end{proof}

\begin{prop}\label{global_two_out_of_three_special}
Let $q,q'$ be quadratic forms over $\mathbb Q$. If two of the three
quadratic forms $q$, $q'$, and $q\oplus q'$ are special, then the third is special too.
\end{prop}
\begin{proof} As we already noted, we only need to consider the case where $q$ and $q\oplus q'$ are special. For the sake of simplicity for every quadratic form $r$ over $\mathbb Q$ and for every prime number $l$ let $r_l$ denote the $\mathbb Q_l$-bilinear extension of $r$. Note that for every prime $l$ the quadratic forms $q_l$ and $q_l\oplus q'_l\cong(q\oplus q')_l$ are special. Therefore $q'_l$ is special by Lemma \ref{spec_odd}
and Proposition \ref{2-adic2/3} for every prime $l$. Hence $q'$ is special over $\mathbb Q$  by Theorem \ref{local-global1}.
\end{proof}

\section{Classification of unimodular quadratic forms}

\begin{defn} Let $R$ be an integral domain. Let $(M,\langle\cdot,\cdot\rangle)$ be a
unimodular $R$-lattice and let $N\subseteq M$ be an $R$-submodule. Recall that the
orthogonal complement of $N$ is
$$N^{\perp}=\{m\in M\mid\langle m,n\rangle=0\ (\forall n\in N)\},$$
and we say that $N$ is an orthogonal direct summand of $M$ if $M=N\oplus N^{\perp}$.
\end{defn}
\begin{lemma}\label{summand} Let $R$ be a principal ideal domain and let
$(M,\langle\cdot,\cdot\rangle)$ be a unimodular $R$-lattice. Then a submodule $N\subseteq
M$ is an orthogonal direct summand of $M$ if and only if $N$ equipped with the restriction
of $\langle\cdot,\cdot\rangle$ is unimodular.
\end{lemma}
\begin{proof} Since $N$ is a submodule of the finitely generated free
$R$-module $M$, and $R$ is a principal ideal domain, we get that $N$ is a finitely
generated free $R$-module. So we only need to see that $N$ is an orthogonal direct summand
of $M$ if and only if  the restriction of $\langle\cdot,\cdot\rangle$ onto $N$ is perfect.
For an $R$-module $P$ equipped with a bilinear pairing
$\langle\cdot,\cdot\rangle$, write
$$\lambda_P\colon P\longrightarrow P^\vee,
\qquad x\longmapsto \langle x,\cdot\rangle$$
for the homomorphism induced by the pairing. Suppose first that $M=N\oplus N^\perp$. The
orthogonal decomposition induces a decomposition
$$M^\vee=N^\vee\oplus (N^\perp)^\vee,$$
and, with respect to these decompositions, the isomorphism
$\lambda_M\colon M\to M^\vee$ is the direct sum
$$\lambda_M=\lambda_N\oplus\lambda_{N^\perp}.$$
Since $\lambda_M$ is an isomorphism, so is $\lambda_N$. Therefore the
restriction of the pairing to $N$ is perfect.

Now suppose that the restriction of the pairing to $N$ is perfect. Then
$\lambda_N\colon N\to N^\vee$ is an isomorphism. Define an $R$-linear map $\pi\colon M\to
N$ by the rule:
$$\pi(m)=\lambda_N^{-1}\bigl(\langle m,\cdot\rangle|_N\bigr).$$
For every $n\in N$ one has
$$\pi(n)=\lambda_N^{-1}\bigl(\lambda_N(n)\bigr)=n,$$
so $\pi|_N=\operatorname{id}_N$. It follows that $M=N\oplus\ker(\pi)$. Also note that we
have $m\in\ker(\pi)$ if and only if $\langle m,n\rangle=0$ for every $n\in N$, which is
the same as $m\in N^{\perp}$ by definition. Hence $\ker(\pi)=N^\perp$, and therefore
$M=N\oplus N^{\perp}$, which means that $N$ is an orthogonal direct summand of $M$.
\end{proof}
\begin{defn} Let $(M,\langle\cdot,\cdot\rangle)$ be a unimodular $\mathbb Z_2$-lattice. We
say that this unimodular $\mathbb Z_2$-lattice is even, if $\langle x,x\rangle\equiv
0\mod2$ for every $x\in M$. Otherwise we say that this unimodular $\mathbb Z_2$-lattice is
odd.
\end{defn}
\begin{lemma}\label{decomp_2} Every unimodular $\mathbb Z_2$-lattice $q$ can be written as
an orthogonal direct sum
$$q\cong q_1\oplus q_2\oplus\cdots\oplus q_n$$
of unimodular $\mathbb Z_2$-lattices, where each $q_i$ is either of rank one or even of rank two.
\end{lemma}

\begin{proof} Let $q=(M,\langle\cdot,\cdot\rangle)$. Since $(M,\langle\cdot,\cdot\rangle)$ is unimodular, we have an orthogonal direct decomposition:
$$M=M_1\oplus M_2\oplus\cdots\oplus M_r$$
by claim 93:15 of \cite{OM} on page 258 such that each summand $M_i$ is either  rank one or rank two. Moreover each $M_i$ equipped with the restriction of $\langle\cdot,\cdot\rangle$ is unimodular by Lemma \ref{summand}. Therefore we may assume without loss of generality that $(M,\langle\cdot,\cdot\rangle)$ is an odd unimodular $\mathbb Z_2$-lattice of rank two. Since $M$ is odd, there is an $x\in M$ such that $\langle x,x\rangle\equiv 1\mod2$, and hence $\langle x,x\rangle\in\mathbb Z_2^*$. Therefore the rank one submodule $N\subset M$ generated by $x$ equipped with the restriction of $\langle\cdot,\cdot\rangle$ is unimodular. We get that $M$ is the orthogonal direct sum of $N$ and $N^{\perp}$ by Lemma \ref{summand}. The latter has rank one, since $M$ has rank two, and equipped with the restriction of $\langle\cdot,\cdot\rangle$ is unimodular by Lemma \ref{summand}. So the claim holds for $(M,\langle\cdot,\cdot\rangle)$.
\end{proof}

\begin{defn}\label{diagonal-lattice-definition} A unimodular lattice is diagonalisable if it is an orthogonal direct sum of unimodular rank-one lattices.
\end{defn}
\begin{lemma}\label{stable-diagonalization} For every unimodular $\mathbb Z_2$-lattice $q$ there is a natural number $n$ such that $q\oplus n\langle1\rangle$ is diagonalisable over $\mathbb Z_2$.
\end{lemma}
\begin{proof} Because the orthogonal direct sum of diagonalisable unimodular $\mathbb Z_2$-lattices is diagonalisable, it will be sufficient to show that claim when $q=(M,\langle\cdot,\cdot\rangle)$ is even of rank two by Lemma \ref{decomp_2}. Because $q$ is even, the matrix $A$ of $\langle\cdot,\cdot\rangle$ in a $\mathbb Z_2$-basis has zeros
on the diagonal mod $2$. Its determinant is a unit, so $A$ is
$(\begin{smallmatrix}0 &1\\ 1 &0\end{smallmatrix})$ mod $2$. Because $A$ is symmetric, we get that
$A=(\begin{smallmatrix}2a & 1+2b\\ 1+2b & 2c\end{smallmatrix})$ where $a,b,c\in\mathbb
Z_2$. By rescaling the second basis vector by an invertible element of $\mathbb Z_2$ we
may even assume that $b=0$ in a suitable basis $e_1,e_2$.

Let $e_3$ be a generator of the extra summand $\langle1\rangle$ in
$q\oplus\langle1\rangle$. Put
$$v=e_1+e_2+e_3.$$
Then
$$\langle v,v\rangle=2a+2+2c+1=2(a+c+1)+1\in\mathbb Z_2^\times.$$
Hence the rank-one sublattice $N$ generated by $v$ is unimodular, and therefore it has an
orthogonal complement by Lemma \ref{summand}. Now set
$$w=e_1-(2a+1)e_3.$$
Then
$$\langle w,v\rangle=(2a+1)-(2a+1)=0,$$
so $w\in N^\perp$, and
$$\langle w,w\rangle=2a+(2a+1)^2=4a^2+6a+1\in\mathbb Z_2^\times.$$
Therefore the rank-one sublattice $P$ generated by $w$ is unimodular, and hence it has an
orthogonal complement in $N^{\perp}$ by Lemma \ref{summand}, that is $N^\perp=P\oplus(P^\perp\cap N^\perp)$. The last summand has rank one; being an orthogonal direct
summand of a unimodular lattice, it is also unimodular. Consequently
$q\oplus\langle1\rangle$ is an orthogonal direct sum of three rank-one unimodular
lattices, and hence is diagonalisable over $\mathbb Z_2$.
\end{proof}
\begin{lemma} Let $(M,\langle\cdot,\cdot\rangle)$ be a unimodular $\mathbb Z_2$-lattice.
Then there is an element $\omega\in M$ such that
$$\langle x,x\rangle\equiv\langle x,\omega\rangle\mod2$$
for every $x\in M$. Moreover $\langle\omega,\omega\rangle\mod8$ is independent of the
choice of $\omega$ and only depends on the isometry class of
$(M,\langle\cdot,\cdot\rangle)$.
\end{lemma}
\begin{proof} Because $x\mapsto\langle x,x\rangle\mod2$ induces a linear function on $M/2M$, by the perfectness of $\langle\cdot,\cdot\rangle$ there is such an $\omega$ as in the claim which is also unique mod $2$. Then for every $y\in M$ we compute:
$$\langle\omega+2y,\omega+2y\rangle=\langle\omega,\omega\rangle+4\langle
y,\omega\rangle+4\langle y,y\rangle.$$
However $\langle y,y\rangle\equiv\langle y,\omega\rangle\mod2$, so
$$4\langle y,\omega\rangle+4\langle y,y\rangle=4(\langle y,\omega\rangle+\langle
y,y\rangle)\equiv 0\mod 8.$$
Therefore the self-pairing of a characteristic element has the same
residue modulo $8$ for every lift of its class modulo $2$.
\end{proof}
\begin{notn} For every unimodular $\mathbb Z_2$-lattice $(M,\langle\cdot,\cdot\rangle)$
let $c(M,\langle\cdot,\cdot\rangle)$ denote $\langle\omega,\omega\rangle\mod8$, where
$\omega\in M$ is any element such that $\langle x,x\rangle\equiv\langle
x,\omega\rangle\mod2$ for every $x\in M$.
\end{notn}
\begin{lemma}\label{c-add} Let $q,q'$ be two unimodular $\mathbb Z_2$-lattices. Then
$$c(q\oplus q')\equiv c(q)+c(q')\mod8.$$
\end{lemma}
\begin{proof} Let $q=(M,\langle\cdot,\cdot\rangle)$ and
$q'=(M',\langle\cdot,\cdot\rangle')$, and pick an $\omega\in M$ and an $\omega'\in M'$
such that $\langle x,x\rangle\equiv\langle x,\omega\rangle\mod2$ for every $x\in M$, and
$\langle x',x'\rangle'\equiv\langle x',\omega'\rangle'\mod2$ for every $x'\in M'$. Let
$\langle\cdot,\cdot\rangle''$ denote the orthogonal direct sum of
$\langle\cdot,\cdot\rangle$ and $\langle\cdot,\cdot\rangle'$ on $M\oplus M'$. Then
$$\langle x\oplus x',x\oplus x'\rangle''\equiv\langle x,x\rangle+\langle x',x'\rangle'
\equiv\langle x,\omega\rangle+\langle x',\omega'\rangle'\equiv
\langle x\oplus x',\omega\oplus\omega'\rangle''\mod2$$
for every $x\in M$ and $x'\in M'$. Therefore
$$c(q\oplus q')\equiv\langle\omega\oplus\omega',\omega\oplus\omega'\rangle''\equiv
\langle\omega,\omega\rangle+\langle\omega',\omega'\rangle'\equiv c(q)+c(q')
\mod8,$$
which proves the claim.
\end{proof}
\begin{notn} For every unimodular $\mathbb Z_2$-lattice $q$ let $q_{\mathbb Q}$ denote the
$\mathbb Q_2$-bilinear extension of $q$.
\end{notn}
\begin{thm}\label{dyadic} Let $q$ be a unimodular $\mathbb Z_2$-lattice with discriminant
$[\pm1]$. Then $q_{\mathbb Q}$ is special and $\mathrm{sign}(q_{\mathbb Q})\equiv
c(q)\mod8$.
\end{thm}
We prove Theorem \ref{dyadic} using the following lemmas.
\begin{lemma}\label{lemma11} Every rank one unimodular $\mathbb Z_2$-lattice is isomorphic
to either $\langle1\rangle$, $\langle-1\rangle$, $\langle3\rangle$, or $\langle-3\rangle$.
\end{lemma}
\begin{proof} As we already remarked every rank one unimodular $\mathbb Z_2$-lattice is
isometric to $\langle u\rangle$ for some $u\in\mathbb Z_2^\times$. However every element of $\mathbb
Z_2^\times$ congruent to $1$ mod $8$ is a square in $\mathbb Z_2$, and $\pm1,\pm3$ represent
all congruence classes mod $8$ of invertible elements of  $\mathbb Z_2$, so the claim is
true.
\end{proof}
\begin{lemma}\label{lemma12} The theorem holds in the rank one case.
\end{lemma}
\begin{proof} Note that
\begin{equation}\label{2.12.1}
(\mathbb Q_2^\times)^2\cap\mathbb Z_2^\times=(\mathbb Z_2^\times)^2=
\{x\in\mathbb Z_2\mid x\equiv1\mod8\}.
\end{equation}
So a rank one unimodular $\mathbb Z_2$-lattice with discriminant $\pm1$ is isomorphic to
either $\langle1\rangle$ or $\langle-1\rangle$ by Lemma \ref{lemma11}. Then both
$\mathrm{sign}(q_{\mathbb Q})$ and $c(q)$ are $1$ and $-1$, respectively, so the claim is
true.
\end{proof}
\begin{lemma}\label{no3s} Over $\mathbb Z_2$ the following hold:
\begin{align*}
\langle3\rangle\oplus\langle3\rangle &\cong
\langle-1\rangle\oplus\langle-1\rangle,\tag{i}\\
\langle-3\rangle\oplus\langle-3\rangle &\cong
\langle1\rangle\oplus\langle1\rangle,\tag{ii}
\end{align*}
\end{lemma}
\begin{proof} Note that
$$3\cdot 1^2+3\cdot 2^2=15=(-1)\cdot(-15).$$
Because $-15\equiv1\mod8$, it is a square in $\mathbb Z_2$. Therefore
$$\langle3\rangle\oplus\langle3\rangle\cong\langle-1\rangle
\oplus\langle(-1)\cdot3^2\rangle\cong
\langle-1\rangle\oplus\langle-1\rangle$$
using Lemma \ref{summand}, so we have (i). Using the latter we get that
$$\langle-3\rangle\oplus\langle-3\rangle\cong\langle-1\rangle
\left(\langle3\rangle\oplus\langle3\rangle\right)\cong
\langle-1\rangle
\left(\langle-1\rangle\oplus\langle-1\rangle\right)\cong
\langle1\rangle\oplus\langle1\rangle,$$
so (ii) holds, too.
\end{proof}
\begin{lemma}\label{bruijn2/3} Let $q,q'$ be two unimodular $\mathbb Z_2$-lattices. Assume that two lattices out of $q$, $q'$ and $q\oplus q'$ have discriminant $[\pm1]$ and the theorem holds for both of them. Then the third lattice has discriminant $[\pm1]$ and the theorem holds for it, too.
\end{lemma}
\begin{proof} By the Whitney formula if two lattices out of $q$, $q'$ and $q\oplus q'$ have
discriminant $[\pm1]$, then so is the third. Similarly if two quadratic forms out of $q_{\mathbb
Q}$, $q'_{\mathbb Q}$ and $(q\oplus q')_{\mathbb Q}=q_{\mathbb Q}\oplus q'_{\mathbb Q}$
are special, so is the third by Proposition \ref{2-adic2/3}. Moreover
$$c(q\oplus q')\equiv c(q)+c(q')\mod8$$
by Lemma \ref{c-add}, and
$$\mathrm{sign}(q_{\mathbb Q}\oplus q'_{\mathbb Q})\equiv \mathrm{sign}(q_{\mathbb
Q})+\mathrm{sign}(q'_{\mathbb Q})\mod8$$
by definition. So if the required formula holds for two of the lattices $q$, $q'$ and
$q\oplus q'$, then it holds for the third, too.
\end{proof}
\begin{prop}\label{diag_bruijn} The theorem holds for unimodular $\mathbb Z_2$-lattices
diagonalisable over $\mathbb Z_2$.
\end{prop}
\begin{proof} By Lemma \ref{lemma12} the claim holds in the rank one case. Next we show the claim in the rank two case, so  let $q$ be a unimodular $\mathbb Z_2$-lattice with discriminant $[\pm1]$ such that $q\cong\langle a\rangle\oplus\langle b\rangle$ with
$a,b\in\mathbb Z_2^\times$. By Lemma \ref{lemma11} we may assume that $a$ and $b$ lie in $\{1,\,-1,\,3,\,-3\}$ without loss of generality.  Since
$$\mathrm{disc}(q)=[ab]\in\{[1],[-1]\},$$
either $a,b\in\{1,-1\}$ or $a,b\in\{3,-3\}$. In the first case the claim follows from
Lemmas \ref{lemma12} and \ref{bruijn2/3}. In the second case $q$ is isomorphic to either
$\langle3\rangle\oplus\langle3\rangle$, $\langle -3\rangle\oplus\langle-3\rangle$ or
$\langle3\rangle\oplus\langle-3\rangle$. In the first two cases  $q$ is isomorphic to $\langle-1\rangle\oplus\langle -1\rangle$ or
$\langle1\rangle\oplus\langle1\rangle$, respectively, by Lemma \ref{no3s}, which we already covered. When $q$ is isomorphic to
$\langle3\rangle\oplus\langle-3\rangle$, its discriminant is $[-1]$, so $q_{\mathbb Q}$ is isomorphic to $\langle1\rangle\oplus\langle-1\rangle$ by Lemma \ref{lemma13}. In particular $q_{\mathbb Q}$ is special and
$\mathrm{sign}(q_{\mathbb Q})\equiv0\pmod8$. However
$$c(q)\equiv c(\langle3\rangle)+c(\langle-3\rangle)\equiv 3-3\equiv0\mod8$$
by Lemma \ref{c-add}, so the theorem holds in this case, too.

We prove the claim in general by induction on the rank, so let $q$ be a unimodular $\mathbb Z_2$-lattice with discriminant $[\pm1]$ and rank $n\geq3$ such that we have an orthogonal decomposition:
$$q\cong q_1\oplus q_2\oplus\cdots\oplus q_n,$$
where each $q_i$ is a rank one unimodular $\mathbb Z_2$-lattice. By Lemma \ref{lemma11} we have $\mathrm{disc}(q_i)\in\{[1],[-1],[3],[-3]\}$ for every $i$. The four unit square classes form two cosets modulo the
subgroup generated by $[-1]$. Since $n\geq3$, two indices $i\ne j$
lie in the same coset. Their product therefore has square class $[\pm1]$. Set
$$q'=q_i\oplus q_j,\qquad q''=\bigoplus_{k\neq i,j}q_k.$$
Then $q'$ and $q''$ are non-zero unimodular $\mathbb Z_2$-lattices, and
$q\cong q'\oplus q''$. By construction $\mathrm{disc}(q')=[\pm1]$. Therefore the theorem
holds for $q'$ by the rank two case which we already covered. Moreover by the Whitney
formula $\mathrm{disc}(q'')=[\pm1]$, so the theorem holds for $q''$ by the induction
hypothesis. Therefore the theorem holds for $q$ by Lemma \ref{bruijn2/3}.
\end{proof}
\begin{proof}[Proof of Theorem \ref{dyadic}] Let $q$ be an arbitrary unimodular $\mathbb Z_2$-lattice with discriminant $[\pm1]$. By Lemma
\ref{stable-diagonalization} there is a natural number $n$ such that $q\oplus
n\langle1\rangle$ is diagonalisable over $\mathbb Z_2$. Increasing $n$ by one if necessary, we may assume that $n>0$, since adding
another copy of $\langle1\rangle$ preserves diagonalisability over $\mathbb Z_2$. Since $\langle1\rangle$ has discriminant $[1]$, both $n\langle1\rangle$ and $q\oplus n\langle1\rangle$ have discriminant $[\pm1]$. Proposition \ref{diag_bruijn} therefore applies to both of these lattices, so the theorem holds for $n\langle1\rangle$ and for
$q\oplus n\langle1\rangle$. Now applying Lemma \ref{bruijn2/3} to the three lattices $q$, $n\langle1\rangle$, and $q\oplus n\langle1\rangle$ shows that the theorem also holds for $q$.
\end{proof}
\begin{thm}\label{local-global} Let $q$ be a unimodular quadratic form over
$\mathbb Q$. Then $q$ is special, and hence
$$[q]=\frac{\mathrm{rank}(q)+\mathrm{sign}(q)}{2}\langle1\rangle+\frac{\mathrm{rank}(q)-\mathrm{sign}(q)}{2}\langle-1\rangle.$$
\end{thm}
\begin{proof} Note that if a quadratic form $q$ over $\mathbb Q$ is unimodular with
respect to $\mathbb Z$, then its $\mathbb Q_l$-bilinear extension is unimodular with
respect to $\mathbb Z_l$ for every prime $l$. Indeed if $M$ is a finitely generated, free
$\mathbb Z$-module equipped with a perfect $\mathbb Z$-bilinear symmetric pairing
$\langle\cdot,\cdot\rangle:M \times M\to\mathbb Z$ whose $\mathbb Q$-bilinear extension to
$M\otimes_{\mathbb Z}\mathbb Q$ is isomorphic to $q$, then $M\otimes_{\mathbb Z}\mathbb
Z_l$ is a finitely generated, free $\mathbb Z_l$-module equipped with a perfect $\mathbb
Z_l$-bilinear symmetric pairing, namely the $\mathbb Z_l$-bilinear extension of
$\langle\cdot,\cdot\rangle$,  whose $\mathbb Q_l$-bilinear extension to
$(M\otimes_{\mathbb Z}\mathbb Z_l)\otimes_{\mathbb Z_l}\mathbb Q_l=M\otimes_{\mathbb
Z}\mathbb Q_l$ is isomorphic to the $\mathbb Q_l$-bilinear extension of $q$.

Also note that by Lemma \ref{uni-disc} the discriminant of $q$ is represented by an element of $\mathbb Z^\times=\{\pm1\}$. Therefore for every prime $l$ the $\mathbb Q_l$-bilinear extension of $q$ is unimodular over $\mathbb Z_l$, and its discriminant  is $[\pm1]$. Hence the $\mathbb Q_l$-bilinear extension of $q$ is special for odd $l$ by Corollary \ref{class_odd2}, and it is
 special for $l=2$ by Theorem \ref{dyadic}. So $q$ is special by Theorem \ref{local-global1}. Because a special quadratic form is uniquely determined by its rank and signature, we get that $q$ must be isomorphic to the quadratic form in the claim.
\end{proof}

\begin{proof}[Proof of Theorem \ref{classical}] Let $X^{\mathrm{an}}=X(\mathbb C)$ be the underlying compact complex manifold with its canonical orientation. The cohomology groups in Definition \ref{betti-euler} are those of $X^{\mathrm{an}}$, and the trace map is evaluation on the fundamental class $[X^{\mathrm{an}}]$. Recall that $n=2m$ is the complex dimension, so $X^{\mathrm{an}}$ has real dimension $4m$.

Put $\Lambda=H^{2m}(X^{\mathrm{an}},\mathbb Z)/\mathrm{torsion}$. This is a finitely generated free abelian group, and since $2m$ is even, cup product followed by evaluation on $[X^{\mathrm{an}}]$ is a symmetric bilinear form on it. This pairing is perfect by Poincar\'e duality (see \cite[Theorem 3.30 and Proposition 3.38]{Hat}), so $\Lambda$ is a unimodular $\mathbb Z$-lattice. Its extension of scalars to $\mathbb Q$ is $H^{2m}(X,\mathbb Q)$ with the quadratic form of Definition \ref{betti-euler}. Let $s$ denote the signature of the real extension of this quadratic form. Theorem \ref{local-global} gives
\begin{equation}\label{3.17.1}
[H^{2m}(X,\mathbb Q)]=
\frac{b_{2m}(X)+s}2\langle1\rangle+
\frac{b_{2m}(X)-s}2\langle-1\rangle,
\end{equation}
and in particular $b_{2m}(X)\equiv s\pmod2$, since the two coefficients are integers.

The cycle class map is compatible with products and degrees, and it sends the algebraic Chern classes of $T_X$ to the topological Chern classes of the holomorphic tangent bundle of $X^{\mathrm{an}}$ (see \cite[\S\S19.1--19.2]{Ful}). Hence $c(X)=\langle c_n,[X^{\mathrm{an}}]\rangle$ and $L(X)=\langle L_n(c_1,\ldots,c_n),[X^{\mathrm{an}}]\rangle$, where now $c_i$ are topological Chern classes. Let $x_1,\ldots,x_n$ be the Chern roots of the holomorphic tangent bundle $T$. The real tangent bundle of $X^{\mathrm{an}}$ is the underlying real bundle of $T$, and the complexification of the latter is $T\oplus\overline T$. By the definition $p_i=(-1)^ic_{2i}(\,\cdot\otimes\mathbb C)$ of the Pontryagin classes (see \cite[\S15]{MS}) we get
\[
\sum_i(-1)^ip_i=\prod_{j=1}^n(1+x_j)(1-x_j),
\quad\text{that is,}\quad p_i=\sigma_i(x_1^2,\ldots,x_n^2).
\]
So the formal Pontryagin roots are the $x_j^2$. The Hirzebruch $L$-class is the multiplicative sequence with characteristic power series $\sqrt z/\tanh\sqrt z$ (see \cite[\S19]{MS}), which in the roots $z_j=x_j^2$ is $\prod_jx_j/\tanh x_j$. Therefore $L(X)=\langle L_m(p_1,\ldots,p_m),[X^{\mathrm{an}}]\rangle$, and Hirzebruch's signature theorem (see \cite[Theorem 19.4]{MS} or \cite[Theorem 8.2.2]{Hir}) gives $s=L(X)$. In particular $L(X)$ is an integer.

The top Chern class of a complex vector bundle is the Euler class of the underlying oriented real bundle (see \cite[\S14]{MS}), and the Euler class of the tangent bundle of a closed oriented manifold evaluates on the fundamental class to the Euler characteristic (see \cite[\S11]{MS}). This is the Gauss--Bonnet theorem; together with the compatibility of Chern classes above it gives
\[
c(X)=\chi(X^{\mathrm{an}})=\sum_{q=0}^{4m}(-1)^qb_q(X).
\]
Poincar\'e duality with rational coefficients (see \cite[Proposition 3.38]{Hat}) gives $b_q(X)=b_{4m-q}(X)$, and $(-1)^q=(-1)^{4m-q}$. Splitting the sum at $q=2m$ therefore gives
\[
c(X)=b_{2m}(X)+2\sum_{q<2m}(-1)^qb_q(X)=b_{2m}(X)+2r(X).
\]

Since $\mathbb H=\langle1\rangle\oplus\langle-1\rangle$, adding $r(X)\mathbb H$ to the equation (\ref{3.17.1}) and using $s=L(X)$ gives
\begin{align*}
\chi_B(X)&=\Bigl(\frac{b_{2m}(X)+L(X)}2+r(X)\Bigr)\langle1\rangle+
\Bigl(\frac{b_{2m}(X)-L(X)}2+r(X)\Bigr)\langle-1\rangle\\
&=\frac{c(X)+L(X)}2\langle1\rangle+\frac{c(X)-L(X)}2\langle-1\rangle.
\end{align*}
Both coefficients are integers because $b_{2m}(X)\equiv L(X)\pmod2$ and $r(X)\in\mathbb Z$. Hence $c(X)\equiv L(X)\pmod2$ as well.
\end{proof}

\section{Congruences of characteristic numbers}\label{characteristic-congruence}

In this section we prove two results on these numbers over an arbitrary ground field. The first is a transfer principle. It says that the integral relations among Chern numbers do not depend on the ground field, so it reduces questions about Chern numbers over an arbitrary field to the case of complex varieties, and it is used in the proof of Theorem \ref{cong}. The second consists of congruences between $c(Z)$ and $L(Z)$, which are used in the later sections. Proposition \ref{chern-number-transfer}, the evenness statement in Proposition \ref{euler-signature-congruences}(b) and the integrality of $L(X)$ in Proposition \ref{euler-signature-congruences}(a) appeared in \cite[Section 5]{ELW} (see Proposition 5.5, Corollary 5.6 and Examples 5.8 and 5.10 there), in mildly different forms and under different assumptions. We include full proofs for the convenience of the reader.

\begin{defn} For use below, let $\nu^{\mathbb C}(E)$ denote the multiplicative characteristic class with characteristic series $f$ of
Definition \ref{def1.11}; thus, if $x_1,\ldots,x_r$ are the Chern
roots of a vector bundle $E$, then
\[
\nu^{\mathbb C}(E)=\prod_{i=1}^r f(x_i).
\]
We use the same universal Chern polynomials in the Chow ring for
algebraic bundles and in integral cohomology for complex bundles,
and extend the class to virtual bundles by multiplicativity.
In particular
\[
\nu^{\mathbb C}(-T_X)
=\sum_{j\geq0}\Theta_j(c_1(T_X),\ldots,c_{\dim X}(T_X)),
\]
so $\lambda_m(X)$ is its component of codimension $m$.
\end{defn}

\begin{prop}\label{chern-number-transfer} Let $X$ be a smooth projective variety of dimension $d$ over a field $k$. There are smooth projective varieties $Y_1,\ldots,Y_s$ of dimension $d$ over $\mathbb C$ and integers $n_1,\ldots,n_s$ such that, for every weighted homogeneous polynomial $P\in\mathbb Q[c_1,\ldots,c_d]$ of degree $d$, with $\deg c_i=i$, one has
\begin{equation}\label{chern-number-transfer-eq}
\deg P(T_X)=\sum_{j=1}^s n_j\deg P(T_{Y_j}).
\end{equation}
\end{prop}

\begin{proof} Let $\mathbb L$ be the Lazard ring, embedded in
$\mathbb Z[b_1,b_2,\ldots]$, with $\deg b_i=i$, by the Hurewicz
homomorphism for complex cobordism. For a smooth projective $d$-fold
$Z$, its fundamental polynomial is
$$
F_Z=\sum_{|\alpha|=d}\deg c_\alpha(-T_Z)b_\alpha,
\qquad b_\alpha=b_{\alpha_1}\cdots b_{\alpha_r}.
$$
Here $\alpha$ runs over partitions of $d$, and $c_\alpha$ is the
characteristic class given by the monomial symmetric function indexed
by $\alpha$. These classes form an integral basis of the homogeneous
polynomials in the Chern classes of weighted degree $d$.

Merkurjev's theorem \cite[Theorem 8.2]{Mer} identifies, for every field,
the additive subgroup generated by the fundamental polynomials of
smooth projective varieties with the same embedded Lazard ring
$\mathbb L$. In particular $F_X\in\mathbb L$. Applying the theorem
over $\mathbb C$ and taking the homogeneous component of degree $d$
gives
\[
F_X=\sum_{j=1}^s n_jF_{Y_j},
\]
where $n_j\in\mathbb Z$ and the $Y_j$ are smooth projective varieties
over $\mathbb C$ of dimension $d$.

Comparing coefficients gives
\eqref{chern-number-transfer-eq} for every integral polynomial in the
normal Chern classes. Since
$$
c(-T_Z)c(T_Z)=1,
$$
the passage between normal and tangent Chern classes is an invertible
integral substitution. The equality therefore holds for integral
polynomials in the tangent Chern classes, and then for rational
polynomials by linearity.
\end{proof}

We now prove the congruences between the top Chern number and the $L$-genus used in the later sections. The proof only uses the Hirzebruch--Riemann--Roch theorem and Serre duality, so it works over every ground field.

\begin{prop}\label{euler-signature-congruences} Let $X$ be a smooth projective variety over an arbitrary field.
\begin{enumerate}[(a)]
\item If $\dim X=2m$, then $L(X)$ is an integer and
\[
L(X)\equiv(-1)^m c(X)\pmod 4.
\]
Consequently $c(X)$ and $L(X)$ have the same parity, and
\[
\frac{c(X)-L(X)}2\equiv m\,c(X)\pmod 2.
\]
\item If $\dim X$ is odd, then $c(X)$ is even.
\end{enumerate}
\end{prop}

\begin{proof}
Let $k$ be the ground field and put $n=\dim X$. For $0\leq p\leq n$ put
\[
a_p=\chi(X,\Omega_X^p)=\sum_i(-1)^i\dim_kH^i(X,\Omega_X^p),
\qquad
\chi_y(X)=\sum_{p=0}^na_py^p\in\mathbb Z[y].
\]
Let $x_1,\ldots,x_n$ be the Chern roots of $T_X$, that is, we write $c(T_X)=\prod_i(1+x_i)$ formally by the splitting principle. The Hirzebruch--Riemann--Roch theorem holds over every field, being the case of the structure morphism $X\to\operatorname{Spec}k$ of the Grothendieck--Riemann--Roch theorem (see \cite[\S15.2]{Ful}). It gives
\[
\chi(X,E)=\deg\bigl[\operatorname{ch}(E)\operatorname{td}(T_X)\bigr]_n,
\qquad
\operatorname{td}(T_X)=\prod_{i=1}^n\frac{x_i}{1-e^{-x_i}},
\]
for every vector bundle $E$ on $X$. Apply this to $E=\Omega_X^p=\Lambda^p(T_X^\vee)$. The Chern roots of $T_X^\vee$ are $-x_1,\ldots,-x_n$, so $\operatorname{ch}(\Omega_X^p)$ is the $p$-th elementary symmetric polynomial in $e^{-x_1},\ldots,e^{-x_n}$. Multiplying by $y^p$ and summing over $p$ we get
\begin{equation}\label{hrr-chi-y}
\chi_y(X)=\deg\left[\prod_{i=1}^{n}\frac{x_i(1+ye^{-x_i})}{1-e^{-x_i}}\right]_n.
\end{equation}
At $y=-1$ every factor becomes $x_i$, hence
\begin{equation}\label{hrr-chi-minus-one}
\sum_{p=0}^n(-1)^pa_p=\chi_{-1}(X)=\deg\bigl[x_1\cdots x_n\bigr]_n=c(X).
\end{equation}
Now let $n=2m$ and write $Q(x)=x/\tanh x$. At $y=1$ every factor becomes
\[
\frac{x_i(1+e^{-x_i})}{1-e^{-x_i}}=x_i\coth\frac{x_i}2=2Q\Bigl(\frac{x_i}2\Bigr).
\]
The homogeneous part of degree $2m$ of $2^{2m}\prod_iQ(x_i/2)$ is the same as that of $\prod_iQ(x_i)$, so
\begin{equation}\label{hrr-chi-one}
\sum_{p=0}^{2m}a_p=\chi_1(X)=\deg\Bigl[\prod_{i=1}^{2m}Q(x_i)\Bigr]_{2m}=L(X).
\end{equation}
In particular $L(X)$ is an integer.

The sheaf $\Omega_X^n$ is the dualizing sheaf $\omega_X$ of $X$, and Serre duality (see \cite[III, \S7]{Har}) gives $H^i(X,E)^\vee\cong H^{n-i}(X,E^\vee\otimes\omega_X)$ for every vector bundle $E$ on $X$. Hence $\chi(X,E)=(-1)^n\chi(X,E^\vee\otimes\omega_X)$. The wedge product $\Omega_X^p\otimes\Omega_X^{n-p}\to\Omega_X^n$ is a perfect pairing, so $(\Omega_X^p)^\vee\otimes\omega_X\cong\Omega_X^{n-p}$. We conclude that
\begin{equation}\label{serre-duality-hodge}
a_{n-p}=(-1)^na_p\qquad(0\leq p\leq n).
\end{equation}

Let $n=2m-1$. By \eqref{serre-duality-hodge} we have $a_{n-p}=-a_p$, and $(-1)^{n-p}=-(-1)^p$, so the terms of index $p$ and $n-p$ in \eqref{hrr-chi-minus-one} are equal. Since $p\neq n-p$ for every $p$, we get
\[
c(X)=2\sum_{p=0}^{m-1}(-1)^pa_p,
\]
which is even. This proves (b).

Now let $n=2m$. Then \eqref{serre-duality-hodge} reads $a_{2m-p}=a_p$, and $(-1)^{2m-p}=(-1)^p$. Therefore \eqref{hrr-chi-one} and \eqref{hrr-chi-minus-one} give
\[
L(X)=2\sum_{p<m}a_p+a_m,
\qquad
c(X)=2\sum_{p<m}(-1)^pa_p+(-1)^ma_m.
\]
Subtracting $(-1)^m$ times the second equality from the first, the terms $a_m$ cancel and we get
\[
L(X)-(-1)^mc(X)=2\sum_{p<m}\bigl(1-(-1)^{m+p}\bigr)a_p
=4\sum_{\substack{0\leq p<m\\p\not\equiv m\ (\mathrm{mod}\ 2)}}a_p.
\]
This proves the congruence modulo $4$ in (a).

It remains to derive the consequences. Write $L(X)=(-1)^mc(X)+4k$ with $k\in\mathbb Z$. Then $L(X)\equiv c(X)\pmod 2$, and
\[
\frac{c(X)-L(X)}2=\frac{1-(-1)^m}2\,c(X)-2k\equiv m\,c(X)\pmod 2,
\]
since $(1-(-1)^m)/2$ is $1$ for odd $m$ and $0$ for even $m$.
\end{proof}

We next identify the characteristic class occurring in Theorem
\ref{cong}. 

\begin{lemma}\label{complex-wu-congruence}
Let $Y$ be a smooth projective variety over $\mathbb C$ of dimension
$2m$. The integral cycle class of $\lambda_m(Y)$ is a characteristic
element for the middle intersection pairing modulo torsion. In
particular we have:
$$
\deg\bigl(\lambda_m(Y)^2\bigr)\equiv L(Y)\pmod 8.
$$
\end{lemma}

\begin{proof}
Write $M=Y(\mathbb C)$, and let $v(M)$ be its total Wu class. Wu's
formula gives
$$
v(M)=\chi(\mathrm{Sq})\bigl(w(T_M)\bigr),
$$
where $\chi(\mathrm{Sq})$ is the inverse of the total Steenrod square.
The Stiefel--Whitney class of the underlying real tangent bundle is
the reduction of $c(T_Y)$ modulo $2$. For the reduction $x$ of the
first Chern class of a complex line bundle, one has
$$
\mathrm{Sq}(x)=x+x^2,\qquad
\chi(\mathrm{Sq})(x)=x+x^2+x^4+x^8+\cdots.
$$
Let $f(x)$ be the same as in Definition \ref{def1.11}. Then in $\mathbb F_2[[x]]$ we have:
$$f(x)^{-1}=\bigl(1+x+x^3+x^7+\cdots\bigr)^{-1}
=1+x+x^2+x^4+x^8+\cdots.
$$
Indeed, if $g=x+x^2+x^4+\cdots$, then $g+g^2=x$ and
$f(x)=g/x$ modulo $2$, so $f(x)(1+g)=1$. The splitting principle now
gives
\[
v(M)=\operatorname{cl}_2\bigl(\nu^{\mathbb C}(-T_Y)\bigr),
\]
where $\operatorname{cl}_2$ denotes the mod $2$ cycle class map. In particular, the integral cycle class $u=\operatorname{cl}(\lambda_m(Y))\in H^{2m}(M,\mathbb Z)$ lifts $v_{2m}(M)$. Thus, for every $z\in H^{2m}(M,\mathbb Z)$, the defining property of the Wu class implies
$$\langle z\cup z,[M]\rangle
\equiv\langle z\cup u,[M]\rangle\pmod 2.$$

The lattice $H^{2m}(M,\mathbb Z)/\mathrm{torsion}$ is unimodular by
integral Poincar\'e duality, and the image of $u$ is characteristic.
The van der Blij congruence \cite{Blij} therefore gives
$$
\langle u\cup u,[M]\rangle\equiv\sigma(M)\pmod 8,
$$
where $\sigma(M)$ denotes the usual topological signature, with positive
eigenvalues counted positively and negative eigenvalues negatively.
Compatibility of the cycle class map with products and degree identifies
the left-hand side with $\deg(\lambda_m(Y)^2)$. Hirzebruch's signature
theorem identifies $\sigma(M)$ with $L(Y)$, proving the claim.
\end{proof}

\begin{proof}[Proof of Theorem \ref{cong}]
Apply Proposition \ref{chern-number-transfer} with $d=2m$. Both the
$L$-number and $\deg(\lambda_m^2)$ are evaluations of universal rational
polynomials in the tangent Chern classes of weighted degree $2m$;
the latter polynomial has integral coefficients. Hence the same
varieties $Y_j$ and integers $n_j$ satisfy
$$
L(X)=\sum_{j=1}^s n_jL(Y_j),\qquad
\deg\bigl(\lambda_m(X)^2\bigr)
=\sum_{j=1}^s n_j\deg\bigl(\lambda_m(Y_j)^2\bigr).
$$
Each $L(Y_j)$ is the signature of $Y_j(\mathbb C)$, so the first
equality proves $L(X)\in\mathbb Z$. Subtracting the two equalities and
using Lemma \ref{complex-wu-congruence} gives
$$
L(X)-\deg\bigl(\lambda_m(X)^2\bigr)
=\sum_{j=1}^s n_j
\left(L(Y_j)-\deg\bigl(\lambda_m(Y_j)^2\bigr)\right)
\in8\mathbb Z.
$$
This proves the theorem over an arbitrary ground field.
\end{proof}

\section{Reduction to Lefschetz pencils}\label{pencil-reduction}

\begin{notn} Throughout this section $k$ is an algebraically closed field of characteristic $p>0$, $l\neq p$ is a prime, and $X$ is a smooth projective variety over $k$ of pure dimension $2m$. We use the Tate-twisted middle cohomology
$$\Lambda_l(X)=H^{2m}(X,\mathbb Z_l(m))/\mathrm{torsion},\qquad
q_l(X)=\Bigl(H^{2m}(X,\mathbb Q_l(m)),\ (\alpha,\beta)\longmapsto\operatorname{Tr}_X(\alpha\cup\beta)\Bigr).$$
This is the quadratic form of Definition~\ref{l-euler}. Put
$b(X)=b_{2m}(X)$ and let
$d_l(X)=\mathrm{hw}_1(q_l(X))\in\mathbb Q_l^\times/\mathbb Q_l^{\times2}$. For $a\in\mathbb Q^\times$ we write $[a]_l$ for its square class over $\mathbb Q_l$.
\end{notn}

\begin{lemma}\label{euler-determinant-equivalence}
Corollary~\ref{mine2} for $X$ is equivalent to each of the following
conditions:
\begin{equation}\label{cor-condition}
d_l(X)=\bigl[(-1)^{(b(X)-L(X))/2}\bigr]_l
\qquad\text{for every prime }l\ne p,
\end{equation}
and
\begin{equation}\label{cor-condition-euler}
\mathrm{hw}_1(\chi_l(X))=\bigl[(-1)^{m c(X)}\bigr]_l
\qquad\text{for every prime }l\ne p.
\end{equation}
\end{lemma}

\begin{proof}
The Gauss--Bonnet formula in \'etale cohomology, obtained from the
Lefschetz trace formula for the identity \cite[Ch.~25]{MilneEt}
and the self-intersection formula for the diagonal
\cite[Proposition~6.1(a)]{Ful}, identifies $c(X)$ with the
cohomological Euler characteristic. Poincar\'e duality
\cite[Ch.~24]{MilneEt} therefore gives
\begin{equation}\label{etale-gauss-bonnet}
c(X)=\sum_{i=0}^{4m}(-1)^i b_i(X)=b(X)+2r(X)
=\operatorname{rank}\chi_l(X).
\end{equation}
By Proposition~\ref{euler-signature-congruences}(a), $L(X)$ is an
integer, $c(X)\equiv L(X)\pmod2$, and
$(c(X)-L(X))/2\equiv m c(X)\pmod2$. This proves the asserted
integrality and the equivalence of Corollary~\ref{mine2} with
\eqref{cor-condition-euler}. Finally,
\[
\chi_l(X)=[q_l(X)]+r(X)\mathbb H,\qquad
\mathrm{hw}_1(\chi_l(X))=[(-1)^{r(X)}]_l\,d_l(X),
\]
and $(c(X)-L(X))/2=(b(X)-L(X))/2+r(X)$, proving the
equivalence with \eqref{cor-condition}.
\end{proof}

\begin{lemma}\label{etale-characteristic-element} Let $X$ be as above.
\begin{enumerate}[(a)]
\item The cup product and the trace map induce a perfect pairing on $\Lambda_l(X)$, that is, $\Lambda_l(X)$ is a unimodular $\mathbb Z_l$-lattice whose rational extension is $q_l(X)$.
\item If $p\ne2$, then $\Lambda_2(X)$ has a characteristic element $u_X$, that is, an element with $q_2(x,x)\equiv q_2(x,u_X)\pmod 2$ for all $x\in\Lambda_2(X)$, such that
$$
q_2(u_X,u_X)=\deg\bigl(\lambda_m(X)^2\bigr)\equiv L(X)\pmod 8.
$$
In particular the invariant $c(\Lambda_2(X))\in\mathbb Z/8\mathbb Z$ of Section 3, defined before Theorem \ref{dyadic}, equals $L(X)\bmod 8$.
\end{enumerate}
\end{lemma}

\begin{proof} (a) Integral $l$-adic Poincar\'e duality gives a perfect pairing
on cohomology modulo torsion \cite[Theorem~1.2]{Zarhin}. In the
middle degree it identifies $\Lambda_l(X)$ with its $\mathbb
Z_l$-dual, with the componentwise pairings summed if $X$ is
disconnected.

(b) Since $p\neq2$ and $k$ is algebraically closed, $\mu_2\cong\mathbb Z/2$ canonically, so Tate twists modulo $2$ are trivial and we write $H^*(X,\mathbb F_2)$. Let $\mathrm{Sq}$ be the total Steenrod square on mod $2$ \'etale cohomology, and let $c(E)\in H^*(X,\mathbb F_2)$ denote the mod $2$ cycle class of the total Chern class of a vector bundle $E$. 

Let $v=\operatorname{cl}_2\bigl(\nu^{\mathbb C}(-T_X)\bigr)\in H^*(X,\mathbb F_2)$, where $\operatorname{cl}_2$ denotes the mod $2$ \'etale cycle class map. The Chern root calculation in the proof of Lemma \ref{complex-wu-congruence} applies verbatim in \'etale cohomology: for the reduction $x$ of the first Chern class of a line bundle one has $\mathrm{Sq}(x)=x+x^2$, and $f(x)^{-1}=1+x+x^2+x^4+\cdots$ in $\mathbb F_2[[x]]$, so
$$\mathrm{Sq}(v)=c(T_X).$$

Let $w=\sum_rw_r$ be the total Wu class of $X$, where $w_r\in H^r(X,\mathbb F_2)$ is the unique class such that $w_r\cup a=\mathrm{Sq}^r(a)$ for every $a\in H^{4m-r}(X,\mathbb F_2)$; it exists and is unique by Poincar\'e duality. Urabe's \'etale Wu formula \cite[Theorem~0.5 and Corollary~2.22]{Ur}, applied to each connected component, gives
$$\mathrm{Sq}(w)=c(T_X).$$
The total square $\mathrm{Sq}=1+\sum_{r\geq1}\mathrm{Sq}^r$ is invertible on $H^*(X,\mathbb F_2)$, because $\mathrm{Sq}-1$ raises the degree, so its inverse is the finite sum $\sum_{j\geq0}(1-\mathrm{Sq})^j$. Since $\mathrm{Sq}(v)=c(T_X)=\mathrm{Sq}(w)$ we get $w=v$. In particular $w_{2m}=v_{2m}=\operatorname{cl}_2(\lambda_m(X))$, and for every $a\in H^{2m}(X,\mathbb F_2)$ the definition of $w_{2m}$ gives
$$
a^2=\mathrm{Sq}^{2m}(a)=w_{2m}\cup a=v_{2m}\cup a,\qquad\text{so}\qquad\operatorname{Tr}_X(a^2)=\operatorname{Tr}_X(a\,v_{2m}).
$$

 Let $u_X$ be the image of the integral cycle class of $\lambda_m(X)$ in $\Lambda_2(X)$. Reducing integral classes modulo $2$ we get $q_2(x,x)\equiv\operatorname{Tr}_X(\bar x^2)=\operatorname{Tr}_X(\bar x\,v_{2m})\equiv q_2(x,u_X)\pmod 2$ for all $x\in\Lambda_2(X)$, so $u_X$ is characteristic. Since cycle classes are compatible with products and degrees, $q_2(u_X,u_X)=\deg(\lambda_m(X)^2)$, and this is congruent to $L(X)$ modulo $8$ by Theorem \ref{cong}. Finally $c(\Lambda_2(X))\equiv q_2(u_X,u_X)\pmod 8$ by the definition of that invariant.
\end{proof}

\begin{prop}\label{corollary-implies-theorem} Let $X$ be a smooth projective variety of pure dimension $2m$ over $k$ for which condition \eqref{cor-condition} holds. Then $c(X)$ and $L(X)$ are integers of the same parity, and for every prime $l\neq p$
$$
\chi_l(X)=\frac{c(X)+L(X)}2\langle1\rangle+\frac{c(X)-L(X)}2\langle-1\rangle\quad\text{in }\widehat{\mathrm W}(\mathbb Q_l).
$$
In other words, Theorem \ref{mine} holds for $X$. Conversely Theorem \ref{mine} for $X$ implies \eqref{cor-condition}, so the two statements are equivalent.
\end{prop}

\begin{proof}
The integrality and the parity are part of Proposition \ref{euler-signature-congruences}(a). Write $b=b(X)$, $r=r(X)$ and $s=L(X)$, so that $s\equiv b\pmod 2$ by \eqref{etale-gauss-bonnet}. By $c=b+2r$ and $\mathbb H=\langle1\rangle+\langle-1\rangle$ it suffices to prove
\begin{equation}\label{middle-class}
[q_l(X)]=\frac{b+s}2\langle1\rangle+\frac{b-s}2\langle-1\rangle\quad\text{in }\widehat{\mathrm W}(\mathbb Q_l)
\end{equation}
for every $l\neq p$, since adding $r\mathbb H$ turns the right-hand side into $\frac{c+s}2\langle1\rangle+\frac{c-s}2\langle-1\rangle$.

First assume that $l$ is odd. By Lemma \ref{etale-characteristic-element}(a) the quadratic form $q_l(X)$ is unimodular, and by \eqref{cor-condition} its discriminant is $[(-1)^{(b-s)/2}]_l$. Now Lemma \ref{odd-determinant-criterion} gives \eqref{middle-class}.

Now assume that $l=2$ which occurs only for $p\neq2$. By Lemma \ref{etale-characteristic-element}(a) the lattice $\Lambda_2(X)$ is unimodular, and by \eqref{cor-condition} its discriminant is $[\pm1]_2$. Theorem \ref{dyadic} shows that $q_2(X)$ is special, so $q_2(X)\cong a_+\langle1\rangle\oplus a_-\langle-1\rangle$ with $a_++a_-=b$, and that $s_0=a_+-a_-$ satisfies $s_0\equiv c(\Lambda_2(X))\pmod 8$. By Lemma \ref{etale-characteristic-element}(b) we get $s_0\equiv s\pmod 8$. Therefore
$$
[q_2(X)]=\frac{b+s}2\langle1\rangle+\frac{b-s}2\langle-1\rangle+\frac{s_0-s}2\bigl(\langle1\rangle-\langle-1\rangle\bigr).
$$
Here $(s_0-s)/2$ is divisible by $4$, and $4(\langle1\rangle-\langle-1\rangle)=8\langle1\rangle-4\mathbb H=0$ in $\widehat{\mathrm W}(\mathbb Q_2)$, because the special quadratic forms $8\langle1\rangle$ and $4\mathbb H$ have the same rank and signature modulo $8$, so they are isometric by Proposition \ref{spec_2}. This proves \eqref{middle-class}.

For the converse, subtracting $r\mathbb H$ from the formula of Theorem \ref{mine} gives \eqref{middle-class}, and taking determinants, which is a homomorphism $\widehat{\mathrm W}(\mathbb Q_l)\to\mathbb Q_l^\times/\mathbb Q_l^{\times2}$, gives \eqref{cor-condition}.
\end{proof}

\begin{prop}\label{reduction-to-pencils} Let $m\geq1$. Assume that condition \eqref{cor-condition} holds for
\begin{enumerate}[(i)]
\item every smooth projective variety over $k$ of pure dimension $2m-2$, and
\item every smooth projective variety $Y$ over $k$ of pure dimension $2m$ which admits a Lefschetz fibration $Y\to\mathbb P^1_k$ in the sense of Section \ref{lefschetz-discriminant-section}.
\end{enumerate}
Then \eqref{cor-condition} holds for every smooth projective variety over $k$ of pure dimension $2m$.
\end{prop}

\begin{proof}
By \eqref{cor-condition-euler} we have to show $\mathrm{hw}_1(\chi_l(X))=[(-1)^{mc(X)}]_l$ for every $l\ne p$. Both sides are multiplicative over the connected components of $X$, so we may assume that $X$ is connected. Let $X\hookrightarrow\mathbb P^N$ be a projective embedding. By \cite[Expos\'e XVII, Th\'eor\`eme 2.5.1]{SGA7}, composing it with the Veronese embedding of any degree $d\geq2$ gives a Lefschetz embedding. Thus there is a pencil of hyperplane sections whose base locus $B\subset X$ is a smooth complete intersection of codimension two, such that the blow-up $Y=\operatorname{Bl}_BX$, together with the morphism $f:Y\to\mathbb P^1_k$ given by the pencil, is a Lefschetz fibration. (In characteristic two the fibres have odd dimension $2m-1$, so their ordinary quadratic singularities have nondegenerate polar form.) The variety $Y$ is smooth and projective of pure dimension $2m$, and $B$ has pure dimension $2m-2$.

Let $\pi:Y\to X$ be the blow-up, let $j:E\hookrightarrow Y$ be the exceptional divisor, $\rho:E=\mathbb P(N_{B/X})\to B$ the projection, and $\xi=c_1(\mathcal O_E(1))$. The cohomological blow-up formula \cite[Expos\'e XVIII, Th\'eor\`eme 2.2.2]{SGA7} gives an isomorphism
$$
H^{i}(X,\mathbb Q_l)\oplus H^{i-2}(B,\mathbb Q_l)(-1)\xrightarrow{\ \sim\ }H^{i}(Y,\mathbb Q_l),
\qquad(\alpha,\beta)\longmapsto\pi^*\alpha+j_*\rho^*\beta,
$$
in every degree $i$. Hence $b_i(Y)=b_i(X)+b_{i-2}(B)$ for all $i$, where $b_{i}=0$ for $i<0$, and therefore
$$
b(Y)=b(X)+b(B),\qquad r(Y)=r(X)+r(B),\qquad c(Y)=c(X)+c(B),
$$
the last equality following from \eqref{etale-gauss-bonnet}. Take $i=2m$ and twist by $m$, so that the isomorphism identifies $H^{2m}(X,\mathbb Q_l(m))\oplus H^{2m-2}(B,\mathbb Q_l(m-1))$ with $H^{2m}(Y,\mathbb Q_l(m))$. The summands are orthogonal and the quadratic form on the second one is $-q_l(B)$. Indeed $\pi$ has degree one, so $\operatorname{Tr}_Y(\pi^*\alpha\cup\pi^*\alpha')=\operatorname{Tr}_X(\alpha\cup\alpha')$. By the projection formula, and since $\pi\circ j=i_B\circ\rho$ where $i_B:B\hookrightarrow X$ is the inclusion,
$$
\operatorname{Tr}_Y(\pi^*\alpha\cup j_*\rho^*\beta)=\operatorname{Tr}_B\bigl(\rho_*(1)\cup i_B^*\alpha\cup\beta\bigr)=0,
$$
because $\rho_*1=0$. Finally $N_{E/Y}=\mathcal O_E(-1)$, so the self-intersection formula and $\rho_*\xi=1$ give
$$
\operatorname{Tr}_Y(j_*\rho^*\beta\cup j_*\rho^*\gamma)=-\operatorname{Tr}_E\bigl(\xi\cup\rho^*(\beta\cup\gamma)\bigr)=-\operatorname{Tr}_B(\beta\cup\gamma).
$$
So $q_l(Y)\cong q_l(X)\perp(-q_l(B))$. Adding $r(Y)\mathbb H=r(X)\mathbb H+r(B)\mathbb H$ and using $\langle-1\rangle\mathbb H=\mathbb H$ we get
$$
\chi_l(Y)=\chi_l(X)+\langle-1\rangle\chi_l(B)\quad\text{in }\widehat{\mathrm W}(\mathbb Q_l).
$$
Since $\operatorname{rank}\chi_l(B)=c(B)$ by \eqref{etale-gauss-bonnet}, taking determinants gives
$$\mathrm{hw}_1(\chi_l(Y))=
\mathrm{hw}_1(\chi_l(X))\cdot[(-1)^{c(B)}]_l\cdot\mathrm{hw}_1(\chi_l(B)).$$
By assumption (ii) and \eqref{cor-condition-euler} we have $\mathrm{hw}_1(\chi_l(Y))=[(-1)^{mc(Y)}]_l$, and by assumption (i), applied to $B$ of dimension $2(m-1)$, we have $\mathrm{hw}_1(\chi_l(B))=[(-1)^{(m-1)c(B)}]_l$. Since square classes of signs are their own inverses, the preceding determinant identity gives
\[
\mathrm{hw}_1(\chi_l(X))
=\bigl[(-1)^{m(c(X)+c(B))+c(B)+(m-1)c(B)}\bigr]_l
=\bigl[(-1)^{mc(X)}\bigr]_l .
\]
\end{proof}

\section{Fourier determinants and coefficient descent}\label{fourier-descent}

\begin{notn} Throughout this section $k$ is algebraically closed of characteristic $p>0$, $l\ne p$, and $K=\Ql(\zeta_p)$. Put
$\Gamma=\operatorname{Gal}(K/\Ql)$. Choose a nontrivial character
$\psi:\mathbb F_p\to K^\times$, write $\psi_a(b)=\psi(ab)$, and define
$c_\sigma\in\mathbb F_p^\times$ by $\sigma\psi=\psi_{c_\sigma}$.
For $a\in\mathbb F_p^\times$, write $[a](t)=at$ on
$\Aff^1_t$ and put $\iota=[-1]$. For a $\Ql$-vector space or sheaf $V$, the subscript $K$ means $V_K=V\otimes_{\Ql}K$. Let $\mathcal L_{\psi_a}$ be the rank-one Artin--Schreier sheaf on $\Aff^1_w$ associated to $\psi_a$ via the torsor $z^p-z=w$.
For a morphism $h:Y\to\Aff^1_w$, write
$\mathcal L_{\psi_a}(h)=h^*\mathcal L_{\psi_a}$
\cite[(1.1.3.6)]{Lau}. The stalk of $\mathcal L_{\psi_a}(h)$ at a
geometric point of $Y$ is the space of $K$-valued functions $g$ on
the fibre of $z^p-z=h$ satisfying $g(z+r)=\psi_a(r)g(z)$ for
$r\in\mathbb F_p$.
\end{notn}

\begin{defn}\label{twist_defi} Let $T$ be $\GG_m$, or the punctured henselian neighbourhood of $0$ or $\infty$ in $\PP^1_t$. A \emph{local system with twisted descent and duality data} is a lisse $K$-sheaf $\mathscr V$ on $T$
equipped with a perfect pairing
\[
b:\mathscr V\otimes\iota^*\mathscr V\longrightarrow K
\]
and isomorphisms $\rho_\sigma:{}^\sigma\mathscr V\xrightarrow{\sim}
[c_\sigma]^*\mathscr V$ for $\sigma\in\Gamma$, where
${}^\sigma\mathscr V$ denotes coefficient conjugation, with iterated conjugation
given by multiplication in $\Gamma$. The pairing and the
isomorphisms are required to satisfy
\[
\iota^*b=b^{\mathrm{op}},\qquad
\rho_1=1,\qquad
\rho_{\sigma\tau}=[c_\tau]^*\rho_\sigma\circ{}^\sigma\rho_\tau,
\]
and
\[
[c_\sigma]^*b\circ
(\rho_\sigma\otimes\iota^*\rho_\sigma)={}^\sigma b.
\]
Note that in the first identity the tensor factors are interchanged: on fibres it
says $b_{-t}(w,v)=b_t(v,w)$. An isomorphism of such objects must preserve
both the pairings and every $\rho_\sigma$. A \emph{quadratic line over $\Ql$} is a one-dimensional $\Ql$-vector space $D$ with a nondegenerate symmetric bilinear form $q_D$. 
\end{defn}

\begin{lemma}\label{descent}
Let $\mathscr D$ be a rank-one local system with twisted descent and
duality data. If $\mathscr D$ is unramified at $z=0$ (respectively
$z=\infty$), the fibre of its lisse extension at $z$, with its pairing,
descends to a quadratic line $(D_z,q_z)$ over $\Ql$. The invariant
\[
\delta_z(\mathscr D,b,\rho)=[q_z]\in\Ql^\times/\Ql^{\times2}
\]
is multiplicative under tensor products and is preserved by
isomorphisms with twisted descent and duality data.
\end{lemma}

\begin{proof} The pairing and the $\rho_\sigma$ extend uniquely across $z$.
Every dilation fixes $z$, so the cocycle becomes ordinary semilinear
Galois descent on the fibre. The identity $\iota^*b=b^{\mathrm{op}}$
makes the fibre pairing symmetric, and its compatibility with the
$\rho_\sigma$ makes it descend to $\Ql$. The last two claims follow from the fact that both fibre formation and Galois descent
commute with tensor products.
\end{proof}

We write $\delta_z(\mathscr D)$ for $\delta_z(\mathscr D,b,\rho)$
when the pairing and descent maps are understood.

\begin{example}\label{character-example}
Let $(D,q)$ be a quadratic line over $\Ql$. Fix a scalar $u\in k$,
so $t\mapsto ut$ is a linear function of the base coordinate $t$.
For $a\in\mathbb F_p^\times$ put
\begin{equation}\label{constant-example}
\mathscr D_a=\mathcal L_{\psi_a}(ut)\otimes_{\Ql}D.
\end{equation}
The product of two functions for opposite characters on the torsor
$z^p-z=ut$ is constant on each fibre, giving
\[
\mathcal L_{\psi_a}(ut)\otimes\mathcal L_{\psi_{-a}}(ut)
\xrightarrow{\sim}K.
\]
Pullback under $z\mapsto cz$ gives $[c]^*\mathscr D_a\simeq
\mathscr D_{ca}$, since $\psi_a(cr)=\psi_{ca}(r)$. In particular
$\iota^*\mathscr D_1\simeq\mathscr D_{-1}$. Using this identification,
the multiplication map tensored with $q$ defines a pairing $b$
on $\mathscr D_1\otimes\iota^*\mathscr D_1$. It satisfies
$\iota^*b=b^{\mathrm{op}}$ by commutativity of multiplication and
symmetry of $q$. Coefficient conjugation identifies
${}^\sigma\mathscr D_1$ with $\mathscr D_{c_\sigma}$, using the
$\Ql$-structure on $D$. Composing with the inverse of the pullback
identification gives $\rho_\sigma:{}^\sigma\mathscr D_1\to
[c_\sigma]^*\mathscr D_1$. The dilations compose by multiplication
of their scalars and commute with coefficient conjugation. Both
operations preserve multiplication of functions and the pairing on
$D$, so the $\rho_\sigma$ satisfy the cocycle in Definition \ref{twist_defi} and preserve $b$.

The torsor is finite \'{e}tale over all of $\Aff^1_t$, so
$\mathscr D_1$ is unramified at $0$ and Lemma~\ref{descent} applies.
At $t=0$ the fibre of the torsor is $\mathbb F_p$. Evaluation at
$z=0$ sends the basis function $z\mapsto\psi_a(z)$ of the character
line to $1$, identifying the fibre of $\mathscr D_a$ with $D_K$.
The two opposite basis functions multiply to $1$, so the pairing
on the fibre is $q_K$. Pullback by $z\mapsto c_\sigma z$ and
coefficient conjugation send the basis function for $\psi_1$ to
the same basis function for $\psi_{c_\sigma}$. Thus, under
evaluation at $0$, the maps $\rho_\sigma$ are the usual
coefficient descent on $D_K$. The fibre with its pairing therefore
descends to the original quadratic line $(D,q)$, and
$\delta_0(\mathscr D_1)=[q]$.
For the choice $u=0$, the equation is $z^p-z=0$ for every $t$.
The torsor is then $\mathbb F_p\times\Aff^1_t$ and extends to
$\mathbb F_p\times\PP^1_t$. The functions $z\mapsto\psi_a(z)$
give bases of the character lines over all of $\PP^1_t$. In
these bases the opposite-character multiplication and the
descent maps have the same descriptions at $t=\infty$ as at
$t=0$. Thus the fibre at $t=\infty$ with its pairing also
descends to $(D,q)$, and Lemma~\ref{descent} gives
$\delta_\infty(\mathscr D_1)=[q]$.
Conversely, if a rank-one local system with twisted descent and duality
data extends as a constant sheaf on $\PP^1_t$, its extended pairing and
descent maps are maps of constant sheaves, determined by their values
at $t=0$. It is therefore isomorphic, with these data, to $\mathscr D_1$
in \eqref{constant-example} with $u=0$ and $(D,q)$ the quadratic line
obtained from its fibre at $t=0$ by Lemma~\ref{descent}.
\end{example}

\begin{defn}\label{global-Fourier} Let $C=\PP^1_x$, let $j:U\hookrightarrow C$ be an open
immersion with $\infty\in U$, and let $E$ be a lisse $\Ql$-sheaf
on $U$ equipped with a perfect alternating pairing
$\beta:E\otimes E\to\Ql(1)$. Set $F=j_*E$, using the ordinary
sheaf pushforward. On a smooth curve the perverse middle extension
of $E[1]$ is the ordinary truncation $\tau_{\le-1}(Rj_*(E[1]))$,
so $j_{!*}(E[1])\simeq F[1]$ \cite[\S2.7]{dCM}. Put
\[
H=H^1(C,F),\qquad
q_H(v,w)=\Tr_C\bigl(\beta_*(v\cup w)\bigr),
\qquad d=\rk E-\dim H^0(C,F).
\]
Middle-extension duality makes $q_H$ nondegenerate and symmetric.

Write $p_x$ and $p_t$ for the projections from
$\Aff^1_x\times\Aff^1_t$. For $a\in\mathbb F_p^\times$ and a
bounded constructible complex $P$ of \'{e}tale $K$-sheaves on
$\Aff^1_x$, the Fourier--Deligne transform is the bounded
constructible complex on $\Aff^1_t$ defined by
\cite[Definition~(1.2.1.1)]{Lau}
\[
\operatorname{FT}_{\psi_a}(P)
=Rp_{t!}\bigl(p_x^*P\otimes\mathcal L_{\psi_a}(xt)\bigr)[1].
\]
Here the kernel is the pullback of the Artin--Schreier sheaf
$\mathcal L_{\psi_a}$ along the multiplication map $(x,t)\mapsto xt$.
Define the sheaf $G_a$ on $\GG_{m,t}$ by
\[
G_a=\mathcal H^{-1}\bigl(
\operatorname{FT}_{\psi_a}(F_K[1]|_{\Aff^1_x})|_{\GG_{m,t}}\bigr),
\]
where $\mathcal H^{-1}$ denotes the ordinary cohomology sheaf in
degree $-1$. If $E=0$, the transform is zero. Otherwise $E$ is
unramified at $x=\infty$, so Laumon's result for slopes $<1$
\cite[Corollary~(2.3.1.3)(i)]{Lau} shows that the restriction of the
transform to $\GG_{m,t}$ has cohomology only in degree $-1$ and that
$G_a$ is lisse. In either case, ordinary truncation gives the canonical
isomorphism
\[
 G_a[1]\xrightarrow{\sim}
 \operatorname{FT}_{\psi_a}(F_K[1]|_{\Aff^1_x})|_{\GG_{m,t}}.
\]
By base change for $Rp_{t!}$, the two shifts $[1]$ in the transform give
\begin{equation}\label{fourier-fibre}
(G_a)_t=H_c^1\bigl(\Aff^1_x,F_K|_{\Aff^1_x}\otimes
\mathcal L_{\psi_a}(tx)\bigr)
\end{equation}
for a geometric point $t\ne0$, with compactly supported cohomology
concentrated in degree one. At $x=\infty$ the
exponential twist has nontrivial wild inertia and $E$ is unramified,
so the twisted sheaf has zero inertia cohomology there.

Cup product, $\beta$, and trace give perfect pairings
\begin{equation}\label{Fourier-pairings}
B_a:G_a\otimes G_{-a}\longrightarrow K.
\end{equation}
The signs from $\beta$ and from degree-one cup product cancel,
so $B_{-a}=B_a^{\mathrm{op}}$. The character identities give
\begin{equation}\label{Fourier-compatibilities}
G_a=[a]^*G_1,\qquad {}^\sigma G_a=G_{c_\sigma a},\qquad
G_{-a}=\iota^*G_a.
\end{equation}
They preserve the pairings and satisfy the cocycle in Definition \ref{twist_defi} above.
Thus $G_1$, and consequently $\det G_1$ with the determinant pairing,
have twisted descent and duality data. 
\end{defn}

\begin{lemma}\label{conductor-rank}
For $s\in C\setminus U$, let $I_s$ be the inertia group at $s$ and
write $a_s(E)=\rk E-\dim E^{I_s}+\Sw_s(E)$ for the Artin conductor.
With $h=\dim H$ and $N=\rk G_a$ for $a\ne0$, we have
\begin{equation}\label{rank-relation}
N=\sum_{s\in C\setminus U}a_s(E),\qquad h=N-2d.
\end{equation}
\end{lemma}

\begin{proof}
Apply Grothendieck--Ogg--Shafarevich
\cite[Theorem~2.2.1.2 and Corollary~2.3.1.3(i)]{Lau}
on $U\cap\Aff^1_x$ to $E_K$ twisted by
$\mathcal L_{\psi_a}(tx)$ for $t\ne0$. The twist leaves the finite
conductors unchanged and has Swan conductor $\rk E$ at infinity,
since $E$ is unramified there. Restoring the invariant stalks at the
finite boundary points gives compactly supported Euler characteristic
$-\sum_{s\in C\setminus U}a_s(E)$. The concentration in degree one
and \eqref{fourier-fibre} give the formula for $N$. On $C$, the same formula applied to $E$, with the invariant stalks restored, gives $\chi(C,F)=2\rk E-N$. By middle-extension duality, $\dim H^2(C,F)=\dim H^0(C,F)$. Hence
$h=N-2(\rk E-\dim H^0(C,F))=N-2d$.
\end{proof}

\begin{prop}\label{comparison}
The monodromy of $G_a$ at $t=0$ is unipotent. In particular
$\det G_a$ is unramified there, and
\begin{equation}\label{comparison-formula}
\delta_0(\det G_1)=[(-1)^d]\cdot\mathrm{hw}_1(q_H)
\quad\text{in }\Ql^\times/\Ql^{\times2}.
\end{equation}
\end{prop}

\begin{proof}
The comparison at $t=0$ goes back to Laumon
\cite[proof of Theorem~(3.4.2), pp.~194--196]{Lau}. We use an
explicit nodal model to compute the pairings on the graded pieces
and track their descent to $\Ql$. Consider the proper family
$g:\mathcal C\to\Aff^1_t$
\begin{equation}\label{AS-family}
U(Z^p-ZW^{p-1})=tXW^p
\quad\text{in }\PP^1_{[X:U]}\times\PP^1_{[Z:W]}\times\Aff^1_t,
\end{equation}
with projection $\pi:\mathcal C\to C=\PP^1_{[X:U]}$ and
$\mathcal A=\pi^*F$. For $t\ne0$ the fibre is $\PP^1_z$, and
$\pi_t$ is the degree-$p$ map $x=(z^p-z)/t$. The group
$A=\mathbb F_p$ acts by $z\mapsto z+b$.
The character decomposition of the finite pushforward on $\Aff^1_x$ is
\[
(\pi_t)_*K=\bigoplus_{a\in\mathbb F_p}
\mathcal L_{\psi_a}(tx).
\]
We choose the eigenspace convention corresponding to this identity.

Work over a geometric point $t\ne0$, suppressing base change in
the notation for $C$ and $\Aff^1_x$. The projection formula
\cite[Proposition~22.5]{MilneEt} gives
\[
R(\pi_t)_*(\pi_t^*F_K)\simeq F_K\otimes R(\pi_t)_*K.
\]
By proper base change the higher direct images of $K$ vanish,
since the geometric fibres of $\pi_t$ are finite. The stalk of
$(\pi_t)_*K$ at $x=\infty$ is $K$ with trivial $A$-action,
since the geometric fibre there has a single point. Thus for
$a\ne0$ the $\psi_a$-summand of $(\pi_t)_*K$ is
$\mathcal L_{\psi_a}(tx)$ extended by zero at infinity. Taking
cohomology of the projection formula and passing to the
$\psi_a$-summand gives
\[
\begin{aligned}
H^1(\mathcal C_t,\pi_t^*F_K)_{\psi_a}
&\simeq H^1\bigl(C,F_K\otimes ((\pi_t)_*K)_{\psi_a}\bigr)\\
&\simeq H_c^1\bigl(\Aff^1_x,F_K|_{\Aff^1_x}\otimes
\mathcal L_{\psi_a}(tx)\bigr)
\simeq (G_a)_t.
\end{aligned}
\]
The second isomorphism uses properness of $C$ to identify
cohomology of the extension by zero with compactly supported
cohomology on $\Aff^1_x$. The last is \eqref{fourier-fibre}.
In particular, for a geometric generic point $\bar\eta$ of
the henselian trait at $t=0$, this identifies
$\mathcal H_a=H^1(\mathcal C_{\bar\eta},\mathcal A_K)_{\psi_a}$
with $(G_a)_{\bar\eta}$, compatibly with the action of inertia.

The components of $\mathcal C_0$ are
$C_b=\{Z=bW\}$ for $b\in\mathbb F_p$ and $B=\{U=0\}$.
The restriction of $\pi$ identifies each $C_b$ with $C$, whereas
$\pi(B)=\{\infty\}$. The only intersections are
$P_b=C_b\cap B$, one ordinary node for each $b$.
Near $P_b$, use $u=U/X$ and $v=z^p-z$; then $uv=t$,
and $v$ is an \'etale coordinate since its derivative is $-1$.
The coefficients are lisse at these nodes. Everywhere else their
possible singularities are pulled back from $F$ in a product
neighbourhood and are locally acyclic in $t$.
The nodal vanishing-cycle calculation
\cite[Expos\'e~XV, \S2.2 and Proposition~3.1.2]{SGA7},
together with the specialization sequence and proper base change
\cite[Expos\'e~XIII, (2.1.8.9) and (2.1.7.1)]{SGA7}, applies
after tensoring at $P_b$ with $E_\infty$.
In particular the only additional nearby-cycle sheaves occur at
the nodes in degree one, with stalk $E_\infty(-1)$ and trivial
inertia. Thus $\mathcal H_a$ has a filtration with trivial inertia
on the graded pieces; its monodromy is unipotent.

Put $V=E_\infty$, the stalk at the smooth point $\infty$, and
$W=H^0(C,F)$. Evaluation is an injection $W\hookrightarrow V$.
If $n:\widetilde{\mathcal C}_0\to\mathcal C_0$ is the
normalization, its elementary exact sequence is
\[
0\longrightarrow\mathcal A_0\longrightarrow
n_*n^*\mathcal A_0\longrightarrow
\bigoplus_b(i_{P_b})_*V\longrightarrow0.
\]
The last arrow takes the difference of the restrictions from the two
branches at each node; this description also verifies exactness on
stalks. Taking cohomology and the $\psi_a$-component, for $a\ne0$,
gives
\begin{equation}\label{normalization-sequence}
0\longrightarrow W_K\longrightarrow V_K\longrightarrow T_a
\longrightarrow H_K\longrightarrow0,
\qquad
T_a=H^1(\mathcal C_0,\mathcal A_{0,K})_{\psi_a}.
\end{equation}
Indeed $B$ has constant coefficients $V$, its $H^1$ is zero,
and $A$ acts trivially on its $H^0$. On the $C_b$ and the nodes,
a character component is identified with one copy of $W_K$, $H_K$,
or $V_K$ by sending $v$ to $(\psi_a(b)v)_b$.
This explains every term and map of the sequence without an
additional choice of a representation-theoretic basis.

Let $L_a=\operatorname{coker}(W_K\to V_K)\subset T_a$;
it has dimension $d$. Specialization injects $T_a$ into
$\mathcal H_a$, because the vanishing cycles have no degree-zero
part.

We compute the pairings on the graded pieces of this filtration.
Under the comparison above, $B_a$ is computed by cup product on
$\mathcal C_{\bar\eta}$ with $\pi^*\beta$, followed by $1/p$ times
the trace. Indeed, the finite trace on the affine part sums over
the $p$ sheets, while the opposite-character evaluation in $B_a$
takes the common value of the product on those sheets.
On $T_a\times T_{-a}$ the specialized pairing factors through the
cohomology of the normalized components, since the trace on a
nodal curve is the sum of the traces on its components. Under
the identifications above, the resulting pairing on the two
copies of $H_K$ is
\[
\frac{1}{p}\sum_{b\in\mathbb F_p}
q_H\bigl(\psi_a(b)v,\psi_{-a}(b)w\bigr)
=q_H(v,w).
\]
Consequently its radicals are exactly $L_a$ and $L_{-a}$.
In particular $T_a\subset L_{-a}^{\perp}$. By the normalization
sequence, $\dim T_a=\dim H+d$, and by \eqref{rank-relation},
$\dim L_{-a}^{\perp}=\rk G_a-d=\dim H+d$. Hence
\[
T_a=L_{-a}^{\perp},\qquad
\mathcal H_a/T_a\xrightarrow{\sim}L_{-a}^{\vee}.
\]
These are the required duality statements: the first and last
graded pieces are dual, and the pairing on the middle pieces is
the scalar extension of the quadratic form $q_H$.

It remains to check that these statements hold over $\Ql$ with
the specified descent. For every $c\in\mathbb F_p^\times$ the map
\begin{equation}\label{family-dilations}
(x,z,t)\longmapsto(x,cz,ct)
\end{equation}
identifies the families over the corresponding parameters.
On component tuples its pullback takes $(\psi_a(b)v)_b$ to
$(\psi_{ca}(b)v)_b$. Coefficient conjugation does the same when
$c=c_\sigma$, with the coefficients conjugated. Therefore the
first and middle graded pieces descend respectively to $V/W$ and
$H$. The last descends to the dual of the first, by the perfect
pairing above. For $c=-1$ the map preserves the two branches of
each node and scales the coordinate of its punctured branch by a
unit, which acts identically on $H^1(\GG_m,K)$. Thus the
reflection gives the transpose pairing, with no additional sign.

The determinant of a filtered space is canonically the determinant
of its graded space, compatibly with these pairings and descent.
Since $\det G_a$ has trivial inertia, this computes its extended
fibre at zero. Choose dual bases of the first and last descended
pieces for $B_a$, and a basis of $H$ with Gram matrix $Q_H$.
The determinant pairing has the same square class as
\[
\det\begin{pmatrix}
0&0&I_d\\
0&Q_H&0\\
I_d&0&0
\end{pmatrix}=(-1)^d\det Q_H.
\]
This proves \eqref{comparison-formula} over $\Ql$.
\end{proof}

\begin{defn} Fix a finite point $s$ of $C$ and the parameter $u=x-s$.
Let $V_s$ be the representation of the inertia group $I_s$ given
by $E$ on the punctured henselian trait at $s$. The Gabber--Katz
canonical extension theorem supplies a functorial local system
$\mathcal E_s$ on $\GG_{m,u}$ with this local representation at
$0$, tame at $\infty$; it is obtained by the canonical retraction
of fundamental groups in \cite[Theorem~2.2.2.2]{Lau},
see also \cite[\S1.4]{Kat}. The canonical-extension functor
commutes with tensor products and duals, so $\beta$ extends as well.

Write $j_0:\GG_{m,u}\hookrightarrow\Aff^1_u$ and
$P_s=j_{0!*}(\mathcal E_{s,K}[1])=(j_{0*}\mathcal E_{s,K})[1]$.
Let $\eta_\infty$ be the generic point of the henselian trait at
$t=\infty$ in $\PP^1_t$. Define
\[
\mathfrak F^{\mathrm{mid}}_{s,a}(V_s)=
\left.\mathcal H^{-1}\bigl(\operatorname{FT}_{\psi_a}(P_s)\bigr)
\right|_{\eta_\infty},
\]
using the coordinate $u$ in the Fourier kernel. Since $\mathcal E_s$
is tame at $u=\infty$, the transform restricts to a lisse sheaf
shifted by $[1]$ on $\GG_{m,t}$ \cite[Corollary~(2.3.1.3)(i)]{Lau}.
Thus $\mathfrak F^{\mathrm{mid}}_{s,a}(V_s)$ is the representation
of inertia at $t=\infty$ on that lisse sheaf.

Laumon's $\mathfrak F^{(0,\infty)}_{\psi_a}(V_s)$ uses the
extension by zero at $u=0$ \cite[Definition~(2.4.2.3)]{Lau}.
Since $\mathcal E_s$ is tame at infinity, Laumon's factor is
obtained by the same restriction at $t=\infty$ with input
$(j_{0!}\mathcal E_{s,K})[1]$
\cite[\S\S2.3.3--2.5]{Lau}. The two inputs are related by
\[
0\longrightarrow j_{0!}\mathcal E_{s,K}
\longrightarrow j_{0*}\mathcal E_{s,K}
\longrightarrow(i_0)_*(V_s^{I_s})_K\longrightarrow0 .
\]
Shift by $[1]$ and apply the Fourier--Deligne transform.
The three transforms on $\GG_{m,t}$ are lisse sheaves shifted by
$[1]$, so taking ordinary cohomology in degree $-1$ and restricting
to $\eta_\infty$ give
\[
0\longrightarrow (V_s^{I_s})_K\longrightarrow
\mathfrak F^{(0,\infty)}_{\psi_a}(V_s)
\longrightarrow\mathfrak F^{\mathrm{mid}}_{s,a}(V_s)
\longrightarrow0.
\]
The first term is constant because the Fourier kernel is trivial
at $u=0$. In particular
\[
n_s:=\dim\mathfrak F^{\mathrm{mid}}_{s,a}(V_s)
=\dim V_s-\dim V_s^{I_s}+\Sw(V_s)=a_s(E),
\]
by \cite[Theorem~2.4.3(i)(b)]{Lau}. An unramified $V_s$ has
zero middle-extension local transform.

We use the middle extension because Verdier duality commutes with
$j_{0!*}$, so $\beta$ induces a self-duality on $P_s$.
The construction is the same as for $G_a$ in
Definition~\ref{global-Fourier}. Cup product, evaluation of opposite
characters, and trace give the pairings in \eqref{Fourier-pairings}
with $P_s$ as input. They are perfect by middle-extension duality
and the vanishing of boundary cohomology at $u=\infty$, where the
exponential twist is wild and $\mathcal E_s$ is tame. The
identifications under $t\mapsto ct$ and coefficient conjugation are
those of \eqref{Fourier-compatibilities}. Restricting the pairings
and identifications to $\eta_\infty$ and taking determinants gives
the twisted descent and duality data.
These data also admit the local nearby-cycle description of
\cite[Lemma~2.4.2.1 and Proposition~2.3.3.1]{Lau}; thus they
depend only on the local middle extension with its pairing and the
chosen parameter. If the determinant is unramified at $t=\infty$,
define
\[
\delta_s(E,\beta;u)=
\delta_\infty\bigl(\det\mathfrak F^{\mathrm{mid}}_{s,1}(V_s)\bigr)
\quad\text{in }\Ql^\times/\Ql^{\times2}.
\]
We abbreviate this to $\delta_s$. For a zero transform the
determinant is the unit quadratic line and $\delta_s=1$.
\end{defn}

\begin{thm}\label{product}
Assume that each $\det\mathfrak F^{\mathrm{mid}}_{s,1}(V_s)$ is
unramified at Fourier infinity. Then
\begin{equation}\label{product-formula}
\mathrm{hw}_1(q_H)=[(-1)^d]\prod_{s\in C\setminus U}\delta_s
\quad\text{in }\Ql^\times/\Ql^{\times2}.
\end{equation}
\end{thm}

\begin{proof} At a finite point $s$, write $x=u+s$. The global
kernel $\mathcal L_{\psi_a}(xt)$ is then the tensor product of
the kernel $\mathcal L_{\psi_a}(ut)$ used for the local factor
and the sheaf $\mathcal L_{\psi_a}(st)$ pulled back from the
$t$-line. Laumon's stationary-phase theorem
\cite[Proposition~2.3.3.1]{Lau} therefore gives at $t=\infty$
\[
G_a\simeq\bigoplus_{s\in C\setminus U}
\mathfrak F^{\mathrm{mid}}_{s,a}(V_s)
\otimes\mathcal L_{\psi_a}(st).
\]
There is no contribution from $x=\infty$: $E$ is unramified
there and the local $(\infty,\infty)$ transform of a tame
representation vanishes \cite[\S2.5.3]{Lau}. The argument that follows is the one in
\cite[proof of Theorem~3.4.2]{Lau}. The extra point needed here
is its compatibility with the specified pairings and coefficient descent.

We verify that point on the construction of stationary phase. In the stationary-phase construction, extend $p_x^*(F_K[1]|_{\Aff^1_x})\otimes\mathcal L_{\psi_a}(xt)$
by zero at $x=\infty$ before taking nearby cycles at $t=\infty$.
These nearby cycles are supported at the points of $C\setminus U$,
and their contributions give the displayed direct sum. The opposite-character evaluation is compatible with nearby cycles
by \cite[Corollary~3.2]{LZ} and with proper direct image and trace
by proper duality. A morphism between complexes supported at two
distinct points is zero. Consequently the summands for different
$s$ are orthogonal, and the pairing on the summand at $s$ is
exactly the local pairing in the definition above. This also
compares that pairing with its Gabber--Katz construction, since
the local nearby-cycle construction is unchanged by that extension.
All maps used here commute with coefficient conjugation and with $t\mapsto ct$ for $c\in\mathbb F_p^\times$. Thus the stationary-phase isomorphism preserves the twisted descent and duality data, as does the induced isomorphism
on determinants.

Put $\gamma=\sum_s n_s s\in k$. In the determinant of the
stationary-phase isomorphism the character factors combine to
$\mathcal L_{\psi_a}(\gamma t)$, since the summand at $s$ has rank
$n_s$. Thus the line
\[
\mathscr N_a=(\det G_a)\otimes
\mathcal L_{\psi_a}(-\gamma t)
\]
restricts on the punctured henselian neighbourhood of $t=\infty$ to
$\bigotimes_s\det\mathfrak F^{\mathrm{mid}}_{s,a}(V_s)$ with its
twisted descent and duality data. The local determinants are
unramified there by hypothesis. At $t=0$, both factors of $\mathscr N_a$
are unramified by Proposition~\ref{comparison} and
Example~\ref{character-example}. Hence $\mathscr N_1$ extends to a
lisse line on $\PP^1_t$, which is constant since $\PP^1_k$ has trivial
\'etale fundamental group. The case $u=0$ of Example~\ref{character-example} gives
$\delta_0(\mathscr N_1)=\delta_\infty(\mathscr N_1)$.

At $t=0$, the character factor $\mathcal L_{\psi_1}(-\gamma t)$ has
invariant $[1]$ by Example~\ref{character-example}. Applying
multiplicativity from Lemma~\ref{descent} at both endpoints gives
\[
\delta_0(\det G_1)=\delta_0(\mathscr N_1)
=\delta_\infty(\mathscr N_1)=\prod_s\delta_s.
\]
Proposition~\ref{comparison} proves the formula.
\end{proof}

\section{Lefschetz fibrations and proof of the main theorem}\label{lefschetz-discriminant-section}

\begin{defn}\label{quadratic-local-system}
Let $X=\Aff^{2m}$ and $Q=\sum_{i=1}^m x_i y_i$, with $m\geq1$.
On $X\times\GG_{m,t}$, the sheaf $\mathcal L_{\psi_a}(tQ)$ is
the pullback of $\mathcal L_{\psi_a}$ along $(x,y,t)\mapsto tQ(x,y)$.
For the projection $\pi:X\times\GG_{m,t}\to\GG_{m,t}$ and
$a\in\mathbb F_p^\times$, define the sheaf
\[
V_a=R^{2m}\pi_!\mathcal L_{\psi_a}(tQ)(m).
\]
By base change for $R\pi_!$ \cite[Expos\'e~XVII, (5.2.8)]{SGA4},
its fibre at a geometric point $t$ of $\GG_{m,t}$ is
\[
(V_a)_t\simeq H_c^{2m}(X_t,\mathcal L_{\psi_a}(tQ))(m),
\]
where $X_t$ is the copy of $X$ over the field of the geometric point.
The change of variables $(x_i,y_i)\mapsto(x_i,ty_i)$ identifies
the family of sheaves with the pullback of $\mathcal L_{\psi_a}(Q)$
from $X$, so $V_a$ is constant. To compute its rank and compare
supports, fix $t\ne0$ and project onto the $x$-coordinates by $p_x$.
The Fourier transform of the constant sheaf on $\Aff^m_y$ gives
\[
Rp_{x!}\mathcal L_{\psi_a}(tQ)=(i_0)_*K(-m)[-2m],
\]
where $i_0:\{0\}\hookrightarrow\Aff^m_x$ and the Fourier parameter
is $(tx_i)_i$ \cite[Proposition~(1.2.3.1)]{Lau}.
The natural map from $Rp_{x!}$ to $Rp_{x*}$ for this kernel is an
isomorphism by \cite[Theorem~(1.3.1.1)]{Lau}. Since the resulting
complex is supported at $0$, taking cohomology on $\Aff^m_x$ gives
an isomorphism from compactly supported to ordinary cohomology on
$X$. Both vanish outside degree $2m$, and $V_a$ has rank one.

Multiplication of functions for opposite characters on the
Artin--Schreier torsor gives
$\mathcal L_{\psi_a}(tQ)\otimes\mathcal L_{\psi_{-a}}(tQ)\simeq K$,
as in Example~\ref{character-example}. On the fibres, take cup
product after forgetting supports on the second factor, then
apply this evaluation and the trace $H_c^{4m}(X,K(2m))\to K$.
The relative cup product and trace give a pairing
\[
B_a^Q:V_a\otimes V_{-a}\longrightarrow K.
\]
It is perfect by Poincar\'e duality and the support comparison above
\cite[Ch.~24, Theorem~24.1]{MilneEt}. The cup-product sign for
interchanging the two degree-$2m$ factors is $+1$. Compatibility
with forgetting supports and commutativity of the character
evaluation give $B_{-a}^Q=(B_a^Q)^{\mathrm{op}}$.

For $c\in\mathbb F_p^\times$, the map on the torsor
$z^p-z=tQ$ sending $(x,y,z,t)$ to $(x,y,cz,ct)$ induces by
pullback $d_{c,a}:[c]^*V_a\xrightarrow{\sim} V_{ca}$, since
$\psi_a(cr)=\psi_{ca}(r)$. In particular $d_{-1,a}$ identifies
$\iota^*V_a$ with $V_{-a}$. Define
$b_a=B_a^Q\circ(1\otimes d_{-1,a})$ on $V_a\otimes\iota^*V_a$.
Conjugating the coefficients gives
\[
\kappa_{\sigma,a}:{}^\sigma V_a\xrightarrow{\sim} V_{c_\sigma a},
\qquad
\rho_{\sigma,a}=d_{c_\sigma,a}^{-1}\circ\kappa_{\sigma,a}:
{}^\sigma V_a\xrightarrow{\sim}[c_\sigma]^*V_a .
\]
The pullbacks compose by multiplication of the scalars, and they
commute with coefficient conjugation. Thus $\rho_{\sigma,a}$
satisfies the cocycle of Definition \ref{twist_defi}. Both
operations preserve the character evaluation, cup product, and
trace, so $\rho_{\sigma,a}$ is compatible with $b_a$. Since
dilation by $-1$ twice is the identity and
$B_{-a}^Q=(B_a^Q)^{\mathrm{op}}$, we have
$\iota^*b_a=b_a^{\mathrm{op}}$. This equips each $V_a$ with twisted
descent and duality data.
\end{defn}

\begin{prop}\label{Gaussian}
For every $a\in\mathbb F_p^\times$ and $z=0,\infty$, the fibre at
$z$ of the lisse extension of $V_a$, with its pairing, descends
under the maps of Definition~\ref{quadratic-local-system} to a
quadratic line over $\Ql$ isometric to
\begin{equation}\label{Gaussian-value}
\langle(-1)^m\rangle.
\end{equation}
\end{prop}

\begin{proof}
First let $m=1$, so $Q(x,y)=xy$. For $t\ne0$, the map
\[
\varpi_t:S_t^\circ=\{(x,y,z)\in\Aff^3:z^p-z=txy\}
\longrightarrow\Aff^2_{x,y},\qquad (x,y,z)\longmapsto(x,y),
\]
is the Artin--Schreier torsor obtained by pulling back
$z^p-z=w$ along $w=tQ(x,y)$. Its group $A=\mathbb F_p$ acts
by translation in $z$, and the $\psi_a$-summand of
$(\varpi_t)_*K$ is $\mathcal L_{\psi_a}(tQ)$. Since $\varpi_t$
is finite, the fibre formula in Definition~\ref{quadratic-local-system}
therefore gives
\[
(V_a)_t\simeq H_c^2(S_t^\circ,K(1))_{\psi_a}.
\]

Write $S^\circ=S_1^\circ$. To compute the pairing on its
cohomology, compactify $S^\circ$ in the smooth projective surface
\[
S=\operatorname{Bl}_{\{(0,b):b\in\mathbb F_p\}}
(\PP^1_x\times\PP^1_z).
\]
On $\Aff^2_{x,z}$ the centre has ideal $(x,z^p-z)$.
Over this affine plane the blow-up is the closure of the graph of
$(x,z)\mapsto[x:z^p-z]$. With coordinates $[r:s]$ on the graph's
projective line, its equation is $xs=(z^p-z)r$. The chart $r\ne0$
has coordinate $y=s/r$ and equation $xy=z^p-z$, so
$(x,y,z)\mapsto(x,z,[1:y])$ identifies $S^\circ$ with this open
chart of $S$. Over each centre $(0,b)$ it contains the affine line
of points $[1:y]$ in the exceptional curve.

Over $\Aff^2_{x,z}$ its complement is cut out by $r=0$,
which is the strict transform of $x=0$.
The rest of the boundary consists of the strict transforms of
$x=\infty$ and $z=\infty$. These three rational curves form a
chain. Translation $z\mapsto z+b$ permutes the blow-up centres
and lifts to $S$. It fixes each boundary component and each
intersection point, so it acts trivially on the cohomology of
the boundary. Localization and its dual with supports therefore
identify both $H_c^*(S^\circ,K)$ and
$H^*(S^\circ,K)$ in every nontrivial character with $H^*(S,K)$.
These identifications preserve the natural map and the trace pairing.

Write $e_b$ for the class in $H^2(S,\Ql(1))$ of the exceptional
curve over $(0,b)$. The blow-up intersection formula gives
$(e_b,e_c)=-\delta_{bc}$. The remaining cohomology of $S$ comes
from $\PP^1\times\PP^1$ and has trivial $A=\mathbb F_p$-action.
Thus the $\psi_a$-line is generated by
$v_a=\sum_b\psi_a(b)e_b$, and
\begin{equation}\label{exceptional-pairing}
(v_a,v_{-a})=-\sum_b\psi_a(b)\psi_{-a}(b)=-p.
\end{equation}
The cover trace is $p$ times the character-sheaf trace, exactly as
in Proposition~\ref{comparison}. The corresponding basis for
$(V_a)_1$ therefore has pairing coefficient $-1$ with its opposite.

For variable $t$, the map $(x,y,z,t)\mapsto(x,ty,z,t)$ identifies
the family of covers $S_t^\circ$ with $S^\circ\times\GG_m$ and
gives a constant basis.
In this trivialization the map $(x,y,z,t)\mapsto(x,y,cz,ct)$
induces on the compactification the map $(x,z)\mapsto(x,cz)$.
Its pullback sends $e_b$ to $e_{c^{-1}b}$ and $v_a$ to $v_{ca}$.
Coefficient conjugation sends $v_a$ to $v_{c_\sigma a}$, so
$\rho_{\sigma,a}$ fixes the chosen basis under the constant
identifications. Reflection identifies the basis for $a$ with
that for $-a$, giving pairing coefficient $-1$. The constant
sheaves and these maps extend across $0$ and $\infty$, and at
either point the basis gives the quadratic form $\langle-1\rangle$ over $\Ql$.

For $m>1$, write $X=\prod_{i=1}^m X_i$ with
$X_i=\Aff^2_{x_i,y_i}$. Put $T=\GG_{m,t}$ and let
$\pi_i:X_i\times T\to T$ be the projections to the parameter line.
Then $X\times T$ is the fibre product over $T$ of the $X_i\times T$.
By additivity of the Artin--Schreier character sheaf
\cite[(1.1.3.2)]{Lau}, we have on this fibre product
\[
\mathcal L_{\psi_a}(tQ)\simeq
\boxtimes_{i=1}^m\mathcal L_{\psi_a}(tx_i y_i),
\]
where the exterior product tensors the pullbacks from the
$X_i\times T$. The K\"unneth isomorphism for cohomology with
compact support \cite[Expos\'e~XVII, (5.4.4)]{SGA4} gives
\[
V_a\simeq\bigotimes_{i=1}^m
  \bigl(R^2\pi_{i!}\mathcal L_{\psi_a}(tx_i y_i)(1)\bigr)
\]
because each factor has cohomology only in degree two. On a
geometric fibre this is the usual compactly supported K\"unneth
isomorphism for the product of the affine planes $X_i$ over the
field of that fibre.

The character sheaf isomorphism comes from adding the coordinates
$z_i$ on the torsors $z_i^p-z_i=tx_i y_i$. This addition is
compatible with the dilations $z_i\mapsto cz_i$, and the character
identities are compatible with coefficient conjugation. The
K\"unneth map therefore respects the identifications used for
twisted descent. The evaluations for opposite characters multiply,
and the trace of an exterior product of top-degree classes is the
product of the traces. Since each class in the pairing has degree
two on its factor, reordering the factors in the cup product
introduces no sign. Thus the tensor product of the bases from $m=1$
is compatible with descent and has pairing coefficient $(-1)^m$.
\end{proof}

\begin{notn} Let $f:Y\to C=\PP^1_k$ be a Lefschetz fibration with $Y$ smooth projective of dimension $2m$. Here this means that the critical
values are distinct and each singular fibre has exactly one
nondegenerate ordinary quadratic singularity. Choose $\infty$
to be a smooth value, let $U$ be the smooth locus of $f$, and let
$D$ be a smooth fibre. Write $\Sigma=C\setminus U$ and
$\nu=|\Sigma|=\#\Crit(f)$.

On $U$ take $E=R^{2m-1}f_*\Ql(m)$, and denote the usual fibre
pairing by $\beta_{\mathrm{fib}}$. In applying Section
\ref{fourier-descent} we use
\[
\beta=-\beta_{\mathrm{fib}}.
\]

For $s\in\Sigma$, let $y_s$ be its critical point. Its
\emph{global vanishing cycle} is the image of a generator of the
rank-one local group
\[
H^{2m-1}_{\{y_s\}}(Y_s,R\Psi\Ql(m))
\longrightarrow H^{2m-1}(Y_{\bar\eta_s},\Ql(m)).
\]
Here $R\Psi$ denotes nearby cycles for $f$ over the henselian
trait at $s$, and $\bar\eta_s$ is its geometric generic point.
Only whether this image is zero will matter. Denote the number of
nonzero and zero images by $\nu_1$ and $\nu_0$, respectively.
Write $a_s(E)$ for the Artin conductor as in
Lemma~\ref{conductor-rank}.
\end{notn}

\begin{lemma}\label{local-factor-lemma}
The middle-extension local Fourier determinant at $s$ is unramified,
and
\begin{equation}\label{local-IC}
a_s(E)=
\begin{cases}1,&\text{if the global vanishing cycle is nonzero},\\
0,&\text{if it is zero},\end{cases}
\qquad
\delta_s=[(-1)^{m a_s(E)}].
\end{equation}
Moreover the punctual summand at a zero global vanishing cycle in
${}^pH^0(Rf_*\Ql[2m](m))$ is a quadratic line
$\langle(-1)^m\rangle$ for the geometric pairing; there is no
punctual summand at a nonzero global vanishing cycle.
\end{lemma}

\begin{proof} Picard--Lefschetz \cite[Expos\'e~XV, Theorem~3.4(ii)--(iii)]{SGA7}
says that inertia on $E$ is a tame transvection if the global
vanishing cycle is nonzero, and is trivial if it is zero.
This proves the conductor assertion. In the second case the local
middle extension is lisse, so its local Fourier transform is zero;
its determinant invariant is the unit $1$.

We explain the reduction to Proposition~\ref{Gaussian} in the
first case, keeping track also of the punctual contribution in
the second. The decomposition theorem gives the decomposition
by supports
\[
\mathcal P_0={}^pH^0(Rf_*\Ql[2m](m))
=j_{!*}(E[1])\oplus\bigoplus_{s\in\Sigma}(i_s)_*J_s.
\]
For the geometric decomposition, see \cite[Theorems~5.3.8 and~5.4.5 and \S6.1]{BBD}. For relative hard Lefschetz over the present ground field, see
\cite[Proposition~3.3.10]{SZ}. The decomposition by distinct supports
is orthogonal for the actual geometric pairing: there are no
morphisms between the middle extension and a punctual perverse
sheaf, or between punctual sheaves at distinct points.

The local vanishing-cycle space of $f$ at $y_s$ has dimension one
\cite[Expos\'e~XV, Proposition~3.1.2]{SGA7}. Write $\varphi_s$
for the degree-zero vector space of $R\Phi_s[-1]$ on a perverse
sheaf. Applying this exact functor, or equivalently
using the specialization sequence in \cite[Expos\'e~XV,
Theorem~3.4(ii)]{SGA7}, gives
\[
1=\dim\varphi_s(j_{!*}(E[1]))+\dim J_s
=a_s(E)+\dim J_s.
\]
The other perverse cohomology sheaves are lisse near $s$ and have
no vanishing cycles; this also follows from that specialization
sequence. Thus when the global cycle is nonzero the entire local
contribution belongs to $j_{!*}(E[1])$, and when it is zero the
entire contribution belongs to $J_s$.

To compare the pairings, take nearby cycles in the Fourier
parameter at $t=\infty$, keeping the source coordinate $u=x-s$.
By the projection formula and proper base change for nearby
cycles along $f\times\mathrm{id}$, the stalk at $u=0$ of the
nearby cycles of the twisted direct image is the cohomology on
$Y_s$ of the nearby cycles of
$\Ql[2m](m)\otimes\mathcal L_{\psi_a}(t(u\circ f))$ on the
inverse image of the affine source line. At points of $Y_s$ where
$f$ is smooth, smooth base change reduces these nearby cycles to
those of $\mathcal L_{\psi_a}(tu)$ on the affine $u$-line
\cite[Expos\'e~XIII, (2.1.7.1)--(2.1.7.2)]{SGA7}. Those vanish
at $u=0$ by stationary phase for the constant sheaf, whose Fourier
transform is supported at $t=0$ \cite[Propositions~(1.2.3.1)
and~(2.3.3.1)]{Lau}. Thus the complex on $Y_s$ is supported at
$y_s$. The same argument applies to the summands of the direct
image that are lisse at $s$ up to shift. The summand at $y_s$
inherits the pairing by compatibility of nearby cycles with
Verdier duality and proper trace, as in Theorem~\ref{product}.
Its description by a stalk makes the comparison compatible with
\'etale localisation over the $u$-line.

The henselian normal-form theorem
\cite[Expos\'e~XV, Proposition~1.3.1 and Corollary~1.3.2(i)]{SGA7}
identifies the germ at $y_s$, over the fixed base parameter $u$,
with $Q=\sum x_i y_i$. In the normal-form theorem, choose the split lift
$\sum_i x_i y_i$ of the special-fibre quadratic form to the strictly
henselian base. The local equation is then $\sum_i x_i y_i=b(u)$.
Smoothness at the critical point implies that $b'(0)\ne0$.
Writing $b(u)=uv(u)$, take the new coordinates $y_i'=y_i/v(u)$.
The equation becomes $\sum_i x_i y_i'=u$, with the base coordinate
$u$ fixed.

For clarity, a proper model computing this local contribution is
\[
g:\left\{\sum x_i y_i=u w^2\right\}
\subset\PP^{2m}\times\Aff^1_u\longrightarrow\Aff^1_u.
\]
The boundary $w=0$ is a product of a smooth quadric with the
$u$-line. After tensoring by $\mathcal L_{\psi_a}(ut)$, its
compactly supported cohomology vanishes for $t\ne0$. Localization
therefore computes the Fourier cohomology on the chart $w=1$.
The dual localization triangle for the opposite character
identifies the corresponding ordinary cohomology, compatibly
with the trace pairing. Over $u\ne0$ the fibres are smooth
odd-dimensional quadrics. Powers of the relative hyperplane class
generate their cohomology over $\Ql$, so the higher direct images
are constant there \cite[Expos\'e~XII, \S3]{SGA7}. In particular
the $(\infty,\infty)$ term of stationary phase vanishes. The
smooth-point argument above leaves only the vertex over $u=0$.
Its Fourier cohomology is
$H_c^{2m}(\Aff^{2m},\mathcal L_{\psi_a}(tQ))(m)$. Stationary phase \cite[Proposition~2.3.3.1]{Lau}, with the
duality compatibility of \cite[Corollary~3.2]{LZ}, identifies the
local contribution with $V_a$ in Definition~\ref{quadratic-local-system},
including the trace pairing, parameter dilation, and coefficient descent.
By Proposition~\ref{Gaussian}, its fibre at Fourier infinity, with
its pairing, descends to the quadratic form $\langle(-1)^m\rangle$ over $\Ql$.

At a nonzero global vanishing cycle this is the local transform
of the middle extension, with the pairing $\beta$ fixed above,
so it proves the asserted value of $\delta_s$. At a zero global
vanishing cycle it is instead the transform of $(i_s)_*J_s$.
With the kernel $\mathcal L_{\psi_a}(ut)$, which is trivial at
$u=0$, this transform gives the constant line $J_s$ with its
geometric pairing. This computes $J_s$. In the two cases the local model contributes through the middle extension and the punctual summand, respectively.
\end{proof}

\begin{thm}\label{Lefschetz-determinant}\label{characteristic-pencil-sign}
For a Lefschetz fibration $f:Y\to\PP^1_k$ as above and every prime $l\ne p$, we have
\[\mathrm{hw}_1(\chi_l(Y))=[(-1)^{m c(Y)}]_l.
\]
\end{thm}

\begin{proof} Use $H,q_H,d$ from Section~\ref{fourier-descent} with the pairing
$\beta=-\beta_{\mathrm{fib}}$, and put $h=\dim H$ and
$b=b_{2m}(Y)$. The product formula and
Lemma~\ref{local-factor-lemma} give
\[\mathrm{hw}_1(q_H)=[(-1)^{d+m\nu_1}].\]
We describe how the quadratic form $q_H$ enters middle cohomology.
For the increasing perverse Leray filtration $P_i$ on
$H^{2m}(Y,\Ql(m))$, duality gives
$(P_i)^\perp=P_{-i-1}$, and the decomposition theorem identifies
\[
P_0/P_{-1}=H^0(C,\mathcal P_0).
\]
Applying hypercohomology to the perverse truncations of
$Rf_*\Ql[2m](m)$ gives the perverse Leray spectral sequence. (For the perverse Leray
filtration and its spectral sequence, and for an example of a
surface fibred over a curve, see \cite[\S\S1.5, 2.4 and Example~1.8.4]{dCM}.) It degenerates at $E_2$, with graded pieces
$H^{-i}(C,{}^pH^i(Rf_*\Ql[2m](m)))$ in middle cohomology.
Verdier duality turns the truncation through perverse degree $i$
into the quotient in degrees at least $-i$. The kernel on
hypercohomology of the map to this quotient is $P_{-i-1}$.
This gives the annihilator identity and shows that $P_{-1}$ is
isotropic. This uses the decomposition and relative hard Lefschetz results
cited in Lemma~\ref{local-factor-lemma}. The middle-extension summand
$j_{!*}(E[1])=F[1]$ contributes $H^0(C,F[1])=H$, of dimension $h$,
to $P_0/P_{-1}$. In the product of two classes of bidegree $(1,2m-1)$
(base degree first), the first fibre factor passes the second base
factor, giving the sign $(-1)^{(2m-1)\cdot1}=-1$. Thus with our choice
of $\beta$, the pairing induced on $H$ is $q_H$. The punctual summands contribute $\bigoplus_s J_s$,
of dimension $\nu_0$. Since $P_0=P_{-1}^{\perp}$, it follows that
$\dim P_{-1}=(b-h-\nu_0)/2$, so in particular the latter is an integer.

Choose a complement $M$ to $P_{-1}$ in $P_0$. The quadratic form on $M$ identifies
with the nondegenerate quadratic form on $P_0/P_{-1}$. In $M^\perp$, cup product
identifies $M^\perp/P_{-1}$ with the dual of $P_{-1}$. Choose a basis
$e_i$ of $P_{-1}$ and lifts $f_i$ of the dual basis in $M^\perp$.
Writing $(\, ,\,)$ for the cup-product pairing, put
$f_i'=f_i-\frac12\sum_j(f_i,f_j)e_j$. The $f_i'$ pair to zero with
one another and satisfy $(e_i,f_j')=\delta_{ij}$. Thus $M^\perp$
is the orthogonal sum of $\dim P_{-1}$ hyperbolic planes, each
contributing a factor $-1$ to the determinant. Together with the
orthogonal decomposition by supports of Lemma~\ref{local-factor-lemma},
this gives
\[
[q_l(Y)]=[q_H]+\nu_0\langle(-1)^m\rangle
+\frac{b-h-\nu_0}{2}\mathbb H.
\]
Adding $r(Y)\mathbb H$, where $b+2r(Y)=c(Y)$, and taking determinants
gives
\[\mathrm{hw}_1(\chi_l(Y))=\left[(-1)^{d+m\nu_1+m\nu_0+(c(Y)-h-\nu_0)/2}\right]_l
=\left[(-1)^{m\nu+(c(Y)-\nu)/2}\right]_l,\]
where the last equality uses $h=\nu_1-2d$, by \eqref{rank-relation}
and Lemma~\ref{local-factor-lemma}.

Put $\mathcal L=f^*T_{\PP^1}$. The differential $df$ is a section
of $\Omega_Y^1\otimes\mathcal L$ whose zeros are the critical points.
At each such point the linearization of $df$ is given by the
nondegenerate polar form of the quadratic term of a local equation
for the fibre, so the zero is simple. The top Chern class formula
for a regular section \cite[\S14.1]{Ful} gives
\[
\nu=\deg c_{2m}(\Omega_Y^1\otimes\mathcal L).
\]
By the splitting principle, tensoring with $\mathcal L$ adds
$c_1(\mathcal L)$ to each Chern root of $\Omega_Y^1$. Hence
\[
c_{2m}(\Omega_Y^1\otimes\mathcal L)
=\sum_{i=0}^{2m} c_i(\Omega_Y^1)c_1(\mathcal L)^{2m-i}.
\]
Since $D$ is the pullback of a point, $[D]^2=0$, and
$T_{\PP^1}\simeq\mathcal O_{\PP^1}(2)$ gives $c_1(\mathcal L)=2[D]$.
Using $c_i(\Omega_Y^1)=(-1)^i c_i(T_Y)$, we obtain
\[
c_{2m}(\Omega_Y^1\otimes\mathcal L)
=c_{2m}(T_Y)-2[D]c_{2m-1}(T_Y).
\]
The normal bundle of $D$ in $Y$ is trivial, so the tangent sequence
gives $c_{2m-1}(T_Y|_D)=c_{2m-1}(T_D)$. The projection formula
then gives $\deg([D]c_{2m-1}(T_Y))=\deg c_{2m-1}(T_D)=c(D)$.
Taking degrees yields
\begin{equation}\label{critical-number}
\nu=c(Y)-2c(D).
\end{equation}
Since $D$ has odd dimension, $c(D)$ is even by
Proposition~\ref{euler-signature-congruences}(b). Thus the exponent
above is
\[
m\nu+\frac{c(Y)-\nu}{2}
=m(c(Y)-2c(D))+c(D)\equiv m c(Y)\pmod2.
\]
This is condition~\eqref{cor-condition-euler} directly.
\end{proof}

\begin{thm}
\label{universal-discriminant}
Let $X$ be smooth projective of pure dimension $2m$ over an algebraically
closed field $k$ of characteristic $p>0$. Then Corollary \ref{mine2}
holds for $X$.
\end{thm}
\begin{proof} By Lemma~\ref{euler-determinant-equivalence}, Corollary~\ref{mine2} is equivalent to condition~\eqref{cor-condition}, which we prove by induction on $m$. For $m=0$ the variety $X$ is a finite set of points and the condition holds trivially, because then $q_l(X)=b(X)\langle1\rangle$ and $L(X)=b(X)$. Let $m>0$ and assume that the condition holds in dimension $2m-2$. For every smooth projective variety of pure dimension $2m$
admitting a Lefschetz fibration, Theorem~\ref{Lefschetz-determinant}
and Lemma~\ref{euler-determinant-equivalence} give
\eqref{cor-condition} in dimension $2m$. Along with the induction
hypothesis in dimension $2m-2$, this verifies both hypotheses of
Proposition~\ref{reduction-to-pencils} and completes the induction.
\end{proof}

\begin{proof}[Proof of Theorem \ref{mine}] By Theorem \ref{universal-discriminant}, Corollary \ref{mine2} holds for $X$, and Lemma~\ref{euler-determinant-equivalence} identifies it with condition~\eqref{cor-condition}. Proposition \ref{corollary-implies-theorem} now gives the theorem, including the integrality and the parity of $c(X)$ and $L(X)$.
\end{proof}

\end{document}